\documentclass{interact}
\usepackage{mathrsfs}
\usepackage{lmodern}
\usepackage{mathtools}
\usepackage{mathrsfs}
\usepackage{epstopdf}
\usepackage[caption=false]{subfig}
\usepackage{multirow}
\usepackage{makecell}
\usepackage{pdflscape}
\usepackage{xcolor}
\usepackage{tikz}
\usepackage{algorithm}
\usepackage{algpseudocode}
\usepackage[title]{appendix}
\usepackage{textcomp}
\usepackage{manyfoot}
\usepackage{enumerate}
\usepackage{listings}
\usepackage[numbers,sort&compress]{natbib}
\bibpunct[, ]{[}{]}{,}{n}{,}{,}
\renewcommand\bibfont{\fontsize{10}{12}\selectfont}
\makeatletter
\def\NAT@def@citea{\def\@citea{\NAT@separator}}
\makeatother
\usepackage[colorlinks=true,citecolor=green,linkcolor=blue,urlcolor=blue]{hyperref}
\usepackage{cleveref}
\hypersetup{%
  pdftitle={An adaptive primal-dual algorithm with an application to distributed optimisation},
  pdfauthor={Santanu Soe}
}
\theoremstyle{plain}
\newtheorem{theorem}{Theorem}[section]

\newtheorem{assumption}{Assumption}[section]
\newtheorem{lemma}{Lemma}[section]
\newtheorem{corollary}{Corollary}
\theoremstyle{definition}
\newtheorem{definition}{Definition}

\theoremstyle{remark}
\newtheorem{remark}{Remark}[section]

\crefname{assumption}{assumption}{assumptions}
\Crefname{assumption}{Assumption}{Assumptions}
\crefname{notation}{notation}{notations}
\Crefname{notation}{Notation}{Notations}

\DeclareMathOperator{\ri}{ri}
\DeclareMathOperator{\dom}{dom}
\newcommand{\bx}{\mathbf{x}}
\newcommand{\by}{\mathbf{y}}
\newcommand{\bz}{\mathbf{z}}
\newcommand{\bp}{\mathbf{p}}
\newcommand{\prox}{\operatorname{prox}}

\begin{document}
\title{An adaptive primal--dual algorithm with an application
to distributed convex optimisation}
\author{%
  \name{Santanu Soe\textsuperscript{a,b}\thanks{%
    CONTACT Santanu Soe. Email:
    \href{mailto:ma22d002@smail.iitm.ac.in}{\texttt{ma22d002@smail.iitm.ac.in}};
    \href{mailto:santanu.soe@student.unimelb.edu.au}{\texttt{santanu.soe@student.unimelb.edu.au}}%
  }}
  \affil{%
    \textsuperscript{a}Department of Mathematics,
    Indian Institute of Technology Madras,
    Sardar Patel Road, Chennai 600036, Tamil Nadu, India;\\\protect
    \textsuperscript{b}School of Mathematics and Statistics,
    The University of Melbourne,
    Parkville, Melbourne, Victoria 3010, Australia
  }
}

\maketitle
\begin{abstract}
In this paper, we propose a simple adaptive method for structured convex optimisation in which the gradient of the smooth term is locally Lipschitz continuous. By “simple”, we mean that the method requires no explicit step-size cap and that the candidate approximating the inverse local Lipschitz constant does not depend on previous step-size updates. We prove convergence of the iterates and establish a sublinear ergodic rate. Furthermore, we derive a distributed algorithm for a multi-agent minimisation problem in which each agent has access only to its own smooth and nonsmooth objective terms. The implementation requires communication between neighbours and scalar aggregation, but no knowledge of the Lipschitz constants of the local gradients. Preliminary numerical experiments are presented to compare the proposed strategies with existing methods.
\end{abstract}

\section{Introduction}\label{sec1}

Suppose that $\mathbb{H}_1$ and $\mathbb{H}_2$ are finite-dimensional real Hilbert spaces. In this paper, we consider the convex minimisation problem
\begin{equation}\label{1.1} \min_{x \in \mathbb{H}_1}~f(x) + g(Kx) + h(x), 
\end{equation}
where $f: \mathbb{H}_1 \to (-\infty, \infty]$ and $g: \mathbb{H}_2 \to (-\infty, \infty]$ are convex, proper, and lower semicontinuous (lsc) functions, $K: \mathbb{H}_1 \to \mathbb{H}_2$ is a linear operator, and $h: \mathbb{H}_1 \to \mathbb{R}$ is a convex, and locally smooth function (i.e., $\nabla h$ is locally Lipschitz), means for every compact subset $C\subset \mathbb{H}_1$, there exists $L_C>0$ such that
\begin{equation*} 
\| \nabla h(x) - \nabla h(y) \| \le L_C \| x - y \|, \quad \forall x, y \in C. 
\end{equation*} 
By introducing the \emph{Legendre--Fenchel conjugate} of $g$, that is $g^*(y)=\sup_{z\in \mathbb{H}_2}\{\langle y,z\rangle -g(z)\}$, one can write the saddle point formulations of \eqref{1.1} as
\begin{equation}\label{eq:saddle_point}
    \min_{x\in \mathbb{H}_1}\max_{y\in\mathbb{H}_2}~\mathbb{L}(x,y)=f(x)+ h(x)+ {\langle Kx, y\rangle}- g^*(y).
\end{equation}
In this context, the intrinsically related \emph{Fenchel-dual problem} is
\begin{equation}\label{eq:dual_problem} 
\max_{u\in\mathbb{H}_2} -(f+h)^*(-K^*u)-g^*(u),
\end{equation}
where $K^*$ denotes the adjoint of $K$. Problems of the form~\eqref{1.1} arise in a wide range of applications, including image reconstruction, machine learning, signal processing and distributed optimisation; see, for example,
\cite{goldstein2015adaptive,r6,tibshirani2005sparsity,
yuan2006model,zhu2008efficient,nedic2009subgradient,yang2011alternating,
chambolle2011first,zou2005regularization,malitsky2026first,atenas2025distributed}. 

\section{Related works}
Several primal--dual algorithms have been developed to solve \eqref{1.1} under the assumption that $\nabla h$ is globally Lipschitz. These include the Condat--V\~u algorithm~\cite{condat2013primal,vu2013splitting}, the \emph{primal--dual fixed point algorithm} (PDFP)~\cite{chen2016primal}, \emph{primal--dual three-operator splitting} (PD3O)~\cite{yan2018new}, \emph{primal--dual Davis--Yin splitting} (PDDY)~\cite{salim2022dualize}, and E-GRPDA~\cite{zhou2022new}. In their standard forms, the admissible step-sizes depend on the Lipschitz constant of $\nabla h$ and the operator norm of $K$, both of which are expensive to compute. Although linesearch-based methods~\cite{malitsky2018first,chang2022goldenlinesearch} 
can remove this dependency, their limitations, such as extra matrix-vector multiplications and additional $\operatorname{prox}$ evaluations, lead us to prefer adaptive algorithms that approximate these parameters locally without relying on linesearch. This technique has been studied for several instances of \eqref{1.1}. For example, Malitsky et al.~\cite{malitsky2020adaptive} proposed an adaptive step-size rule when $f=g=0$, and Vladarean et al.~\cite{vladarean2021first} developed an \emph{adaptive primal--dual algorithm} (APDA) for the case when $f=0$. Furthermore, Latafat et al.~\cite{latafat2023adaptive} introduced the \emph{fully adaptive three-operator splitting method} (adaPDM+) for~\eqref{1.1}, which accommodates gradients of locally Lipschitz operators and uses a linesearch to avoid requiring prior knowledge of $\|K\|$.

Recent adaptive algorithms include aEGRPDA, developed by Soe et al. \cite{soe2026golden,soe2026accelerated}, which has shown good efficiency when nonsmooth functions are structured with a linear operator. However, aEGRPDA has its own limitations. Firstly, the step-size rule requires an explicit step-size cap to prove the convergence of the iterates, thereby affecting the convergence rate, which depends linearly on this constant. Secondly, its second update (see \cite[Algorithm 3, Step 2]{soe2026golden}) to the step-size rule approximates the square of the inverse Lipschitz constant of $\nabla h$; however, it depends on previous step-sizes, which can make the current update smaller, potentially leading to slow convergence. Recently, Soe et al. \cite{soe2026graal} improved the adaptive golden ratio algorithm (aGRAAL) method initially proposed by Malitsky \cite[Algorithm 1]{malitsky2020golden} for solving monotone variational inequalities. The authors \cite{soe2026graal} proposed a simple adaptive algorithm, namely AE-GRAAL, for solving these monotone variational inequality problems, in which the cost function is locally Lipschitz. Note that, although we can apply AE-GRAAL to a suitable reformulation of \eqref{1.1}, the resulting primal--dual algorithms do not provide flexibility in the primal--dual updates. More precisely, the immediate primal update is not used in calculating the subsequent dual update, and both the primal and dual step-sizes are equal; see \cite{chang2021goldengrpda,vladarean2021first} and \cite[Algorithm 1]{soe2026golden} for a detailed discussion. Therefore, we aspire to obtain an algorithm that uses Gauss-Seidel-type updates, provides flexibility in the primal--dual step-sizes, does not require any explicit step-size cap, and whose main candidate for approximating the local Lipschitz constant of $\nabla h$ is simple and effective.

\subsection{Motivations}
The main objective of this paper is to develop an adaptive primal--dual algorithm that uses local information about $\nabla h$ to select appropriate step-sizes during the iterations, thereby eliminating the need for an input of the global Lipschitz constant of $\nabla h$. To achieve this, we introduce Algorithm \ref{algorithm 1}, which incorporates all the desired properties previously discussed. However, note that the proposed algorithm still requires knowledge of $\|K\|$, but this is not a significant limitation because, in most primal-dual algorithms, $\|K\|$ is readily available since $K$ is generally involved in the regularisation terms. For instance, TV regularisation fits the formulation \eqref{1.1} by taking $K$ to be the discrete gradient operator, whose norm satisfies $\|K\|\approx\sqrt{8}$; see \cite{chambolle2011first, chambolle2016ergodic}. The Lipschitz constant of $\nabla h$, on the other hand, may depend on the data and can be substantially larger than $\|K\|$. In sparse logistic regression and ridge regression problems, for instance, the $\ell_1$ and $\ell_2$ regularisation terms can be represented with $K=I$, so that $\|K\|=1$. However, the data fidelity term depends on the spectral properties and scaling of the data matrix, and can be very large in practice. Therefore, it is essential to develop algorithms that can approximate the gradient of $h$ locally while the steps remain nonmonotone.

Our subsequent aim is to establish an adaptive distributed algorithm for the problem~\eqref{eq:distributed_optim}, which includes locally Lipschitz gradient terms. Many distributed algorithms have been formulated to tackle \eqref{eq:distributed_optim} when the smooth term is globally Lipschitz continuous; see \cite{li2019decentralized,shi2015proximal,yin2024golden}. However, in situations where locally smooth functions are present or when estimating the Lipschitz constant of the gradient of the smooth terms is difficult, these algorithms are often impractical for real-world applications (see Section \ref{sec:numerical_experiments} for more details). Although alternatives such as linesearch-based methods exist \cite{atenas2025distributed}, we do not favour them due to the limitations previously discussed regarding linesearch techniques. To address this issue, we propose an adaptive distributed first-order algorithm (Algorithm \ref{algorithm_distributed}) for~\eqref{eq:distributed_optim}. This is achieved by reformulating~\eqref{eq:distributed_optim} into \eqref{1.1} in the appropriate product space and then applying Algorithm \ref{algorithm 1}. Consequently, by changing variables, we derive a suitable distributed algorithm that works under the assumption that the smooth term is locally Lipschitz.

The rest of this paper is structured as follows.
\begin{itemize}
    \item In Section \ref{sec2}, we discuss some useful lemmas and blanket assumptions that apply to the proposed algorithms throughout the paper.
    \vspace{.1cm}
    \item In Section \ref{sec3}, we analyse an adaptive primal-dual algorithm (Algorithm \ref{algorithm 1}) that is derived from the AE-GRAAL \cite{soe2026graal} updates with appropriate changes. We prove global convergence of the iterates and a sublinear rate for the ergodic sequences generated by the algorithm.
    \vspace{.1cm}
    \item In Section \ref{sec:distributed}, we derive a suitable distributed implementation of Algorithm \ref{algorithm 1} for solving multi-agent minimisation problems on an undirected connected network. This algorithm does not require a line search and computes step-sizes via peer-to-peer communication. The convergence of this algorithm is derived as a byproduct of the convergence theorem of Algorithm \ref{algorithm 1}.
    \vspace{.1cm}
    \item In Section~\ref{sec:numerical_experiments}, we present numerical experiments to evaluate the proposed step-size strategy and compare its performance with that of existing methods.
\end{itemize}

\section{Notations, preliminaries and assumptions}\label{sec2}

Let $\mathbb{H}_1$ and $\mathbb{H}_2$ be two finite-dimensional real Hilbert spaces whose inner products and induced norms are denoted by $\langle\cdot,\cdot\rangle$ and $\|\cdot\|$, respectively. Given a linear map
$K:\mathbb H_1\to\mathbb H_2$, its adjoint is denoted by $K^*$ and its operator norm is defined by $\|K\|=\sup_{\|x\|\le1}\|Kx\|.$ Given a proper lower semicontinuous convex function $f:\mathbb H_1\to(-\infty,+\infty]$, its effective domain is $ \dom f
 =\{u\in\mathbb H_1:f(u)<+\infty\}$. For $u\in\dom f$, the subdifferential at $u$ is given by
 \begin{align*}
 \partial f(u)=\{p\in\mathbb H_1:f(v)\ge f(u)
       +\langle p,v-u\rangle~~\forall v\in\mathbb H_1\}.
 \end{align*}
And $\partial f(u)=\varnothing$ if $u\notin\dom f$. For $\tau>0$, the proximal mapping is defined by
\[
 \operatorname{prox}_{\tau f}(v)
 =\operatorname*{argmin}_{u\in\mathbb H_1}
 \left\{f(u)+\frac{1}{2\tau}\|u-v\|^2\right\}.
\]
The minimiser exists and is unique for every $v\in\mathbb H_1$; see~\cite{bauschke2017correction}. Furthermore, the optimality condition for the proximal map yields the following characterisation.
\begin{lemma}\label{usefullemma3}
For $v\in\mathbb H_1$, $p\in\dom f$ and $\tau>0$, $p=\prox_{\tau f}(v)$ if and only if
 \begin{align*}
\langle v-p,u-p\rangle \le \tau\bigl(f(u)-f(p)\bigr)~~\forall u\in\mathbb H_1.
 \end{align*}
\end{lemma}
For a nonempty set $C$, $\delta_C$ denotes the
indicator function over $C$, which gives zero on $C$ and $+\infty$ elsewhere. Throughout, we make 
the following assumption.

\medskip
\begin{assumption}\label{assumption4}
The functions $f:\mathbb H_1\to(-\infty,+\infty]$ and
$g:\mathbb H_2\to(-\infty,+\infty]$ are proper, lower semicontinuous
and convex. The function $h:\mathbb H_1\to\mathbb R$ is convex and locally smooth.
\end{assumption}

\medskip
Now we turn our attention to some preliminaries for an equivalent formulation of~\eqref{1.1}. Introducing $w=Kx$  in~\eqref{1.1} gives the following constraint form
\begin{equation}\label{eq:lagrangian}
 \min_{x\in\mathbb H_1,w\in\mathbb H_2}
 \Phi(x,w):=f(x)+h(x)+g(w)
 \quad\text{subject to}\quad Kx-w=0.
\end{equation}
For a Lagrange multiplier $\lambda\in\mathbb H_2$, define the Lagrangian function
\begin{equation*}
 \mathbb L(x,w,\lambda)
 =\Phi(x,w)+\langle\lambda,Kx-w\rangle.
\end{equation*}
A triple $(x^*,w^*,\lambda^*)$ is a saddle point of $\mathbb L$ if
\begin{equation}\label{eq:prelim_saddle}
 \mathbb L(x^*,w^*,\lambda)
 \le\mathbb L(x^*, w^*,\lambda^*)
 \le\mathbb L(x,w,\lambda^*)~~~\forall(x,w,\lambda).
\end{equation}
Equivalently, this satisfies the following KKT conditions
\begin{equation*}
 0\in\partial f(x^*)+\nabla h(x^*)+K^*\lambda^*,~~ \lambda^*\in\partial g(w^*),~~Kx^*=w^*.
\end{equation*}
We collect all of these triplets and denote the set by $\mathbf \Pi$. Next we work with the following assumption.

\begin{assumption}\label{assumption1}
The proximal mappings of $f$ and $g$ can be evaluated efficiently, and the saddle point set $\mathbf \Pi\neq\varnothing$.
\end{assumption}
A sufficient condition for the latter assumption is that~\eqref{1.1} has a minimiser and
\begin{equation*}
 0\in\operatorname{ri}
 \bigl(K(\operatorname{dom}f)-\operatorname{dom}g\bigr),
\end{equation*}
where ``$\operatorname{ri}$'' denotes the relative interior of a convex set \cite[Definition 6.9]{bauschke2017correction}. Under these conditions, the dual problem \eqref{eq:dual_problem} has a maximiser and has the same optimal value as~\eqref{eq:lagrangian};~see~\cite{Rockafellar+1970}. Let $\Phi^*$ be the common optimal value. Then for $(x,w)\in\mathbb H_1\times\mathbb H_2$, define
\begin{equation}\label{eq:primal_dual_gap}
 \mathbb J(x,w,\lambda)
 :=\mathbb L(x,w,\lambda)-\Phi^*
 =\Phi(x,w)-\Phi^*+\langle\lambda,Kx-w\rangle.
\end{equation}
For any $(x^*,w^*,\lambda^*)\in\mathbf{\Pi}$, note that this also equals
$\mathbb L(x,w,\lambda)-\mathbb L(x^*,w^*,\lambda)$ and by~\eqref{eq:prelim_saddle}, $\mathbb J(x,w,\lambda^*)\ge0$.
For a general multiplier, however, $\mathbb J$ may be negative and does not give much information about residuals as a measure. We therefore take the supremum over the closed ball $\{y\in\mathbb H_2: \|y\|\le b\}$ for some $b>0$ to estimate the objective residual and constraint violation separately; see also~\cite{chang2022grpdarevisited,zhou2022new,chambolle2011first} for related discussions.

\medskip
\begin{lemma}\label{lem:separate_rate_errors}\cite[Lemma 2.2]{soe2026accelerated}
Fix $(x^*,w^*,\lambda^*)\in\mathbf \Pi$ and choose
$b>0$ with $b\ge2\|\lambda^*\|$. If $(x,w)\in\mathbb H_1\times\mathbb H_2$ satisfies
\begin{equation}\label{thm:hypothesis}
 \sup_{\|\lambda\|\le b}\mathbb J(x,w,\lambda)
 \le\varepsilon~~\text{for some }\varepsilon\ge0,
\end{equation}
then
\[
 |\Phi(x,w)-\Phi^*|\le\varepsilon
 ~~\text{and}~~\|Kx-w\|\le\frac{2\varepsilon}{b}.
\]
\end{lemma}

We conclude this section with two elementary facts used in the convergence analysis.
\begin{lemma}\label{UsefulLemma1}
For $u,v,w$ in a real Hilbert space and $\theta\in\mathbb R$,
\begin{subequations}\label{14}
\begin{align}
 2\langle u-v,u-w\rangle
 &=\|u-v\|^2+\|u-w\|^2-\|v-w\|^2,\label{14a}\\
 \|\theta u+(1-\theta)v\|^2
 &=\theta\|u\|^2+(1-\theta)\|v\|^2
   -\theta(1-\theta)\|u-v\|^2.\label{14b}
\end{align}
\end{subequations}
\end{lemma}

\begin{lemma}\label{usefullemma2}
Let $(s_n)_{n\ge0}$ and $(t_n)_{n\ge0}$ be nonnegative real sequences. If $s_{n+1}+t_n\le s_n$ for all $n$, then
$(s_n)$ converges to a finite limit and $\sum_{n=0}^{\infty}t_n<\infty$.
\end{lemma}

\section{An adaptive extended GRPDA}\label{sec3}
In this section, we propose a simplified adaptive algorithm that, unlike aEGRPDA, does not require a step-size cap to prove global convergence. Before presenting the algorithm, we give the parameter choices that are essential for initialising it. 

\medskip
For $1<\psi<3$,  select $\zeta$ such that $\max\{0,\zeta_-\}<\zeta<\zeta_+,$ where 
\begin{equation}
\zeta_\pm:=\frac{\psi-1\pm\sqrt{3(\psi+1)(3-\psi)}}{2\psi}
\label{eq:select_eta_from_the_range}
\end{equation}
Next, set $\chi=1+\frac{1}{\psi}-\zeta$ and choose $\rho$ where
\begin{equation}
1<\rho<\frac{\chi}{\psi}
+\sqrt{\frac{\chi^2}{\psi^2}+\chi\zeta}.
\label{eq:select_rho_from_the_range}
\end{equation}
Finally, select $\sigma$ from
\begin{equation}
0<\sigma<\sigma_{\max}:=
\frac{\min\left\{\chi\zeta,
\chi\zeta+\frac{2\chi\rho}{\psi}-\rho^2\right\}}
{2\left(\zeta+\frac{\chi}{\psi^2}\right)}.
\label{eq:select_sigma_from_the_bound}
\end{equation}
For any $1<\psi<3$, the intervals \eqref{eq:select_eta_from_the_range}--\eqref{eq:select_sigma_from_the_bound} is nonempty; see \cite[Section 4]{soe2026graal} for further details.
For notational convenience, using the convention $0/0=0$, define
\begin{equation*}
L_n :=
\begin{cases}
    \frac{\|\nabla h(x_n)-\nabla h(x_{n-1})\|}{\|x_n-x_{n-1}\|}
\quad\text{if }x_n\neq x_{n-1},\\
0 \hspace{2.8cm}\text{otherwise}
\end{cases}
\end{equation*}
We are now to present the following algorithm.
\begin{algorithm}[H]
\caption{Adaptive Extended GRPDA (AE-GRPDA) for \eqref{1.1}.}
\label{algorithm 1}
\begin{algorithmic}[1]
\State \textbf{Initialization:} 
Let $x_0 \in \mathbb{H}_1$, $y_0 \in \mathbb{H}_2$, and set $z_0 = x_0$. Let $1<\psi<3$ and select $\rho,\sigma$ from \eqref{eq:select_rho_from_the_range}--\eqref{eq:select_sigma_from_the_bound}, respectively. Choose $\beta > 0$ and $\tau_0>0$.
    \State \textbf{Step 1:} \emph{Compute} 
        \begin{align}
            z_n &= \frac{\psi-1}{\psi}x_{n-1} + \frac{1}{\psi}z_{n-1} \label{eq:conv_comb_update},\\
            x_{n} &= \operatorname{prox}_{\tau_{n-1} f}(z_n-\tau_{n-1} K^*y_{n-1}-\tau_{n-1}\nabla h(x_{n-1})). \label{eq:prox_primal_update}
            \end{align}
    \State \textbf{Step 2:} \emph{Update}
    \begin{equation}
         \begin{aligned}
            \tau_n &= \min\left\{\rho\tau_{n-1},\,\frac{\sigma}{2(L_n+\sqrt\beta\|K\|)}\right\} ,\label{eq:step_size_update}\\
           \sigma_n &=\beta\tau_n.
        \end{aligned}
    \end{equation}
    \State \textbf{Step 3:} \emph{Compute}    
        \begin{align}
          w_n &= \operatorname{prox}_{\frac{1}{\sigma_n}g}\Bigl(\frac{y_{n-1}}{\sigma_n} + Kx_n\Bigr)\label{eq:w_n update},\\
          y_n &= y_{n-1} + \sigma_n\bigl(Kx_n - w_n\bigr)\label{eq:y_n update}.
        \end{align}
\end{algorithmic}
\end{algorithm}
Some comments regarding Algorithm \ref{algorithm 1} are in order.
\vspace{8pt}
 \begin{remark}\label{Remark_tau_n}
        The last two updates \eqref{eq:w_n update} and \eqref{eq:y_n update} can be combined using Moreau decomposition as $y_n=\operatorname{prox}_{\sigma_n g^*}\bigl(y_{n-1} + \sigma_n Kx_n\bigr)$. When $\nabla h(x_n) = \nabla h(x_{n-1})$ holds for some $n$, we adopt the convention that $0/0 = 0$ and set $L_n=0$. It is important to observe that the step-size rule given in~\eqref{eq:step_size_update} is simpler than aEGRPDA in the sense that the candidate that approximates the local Lipschitz constant of $\nabla h$ does not depend on previous updates. Furthermore, we do not require an explicit step-size cap to prove the convergence of the iterates.
 \end{remark}
\vspace{8pt}
\begin{remark}\label{rmk:2}
From the step-size rule \eqref{eq:step_size_update}, we can observe two key inequalities: 
\begin{equation*}
    \tau_nL_n\le \frac{\sigma}{2}~~\text{and}~~ \tau_n\|K\|\le\frac{\sigma}{2\sqrt{\beta}}.
\end{equation*}
The two candidates in \eqref{eq:step_size_update} play different roles in establishing convergence of Algorithm~\ref{algorithm 1}. Specifically, the first term contributes to the growth of the current steps, while the second term provides a local approximation to the inverse of the Lipschitz constant of $\nabla h$ without relying on any previous step-sizes. This is different from the approach used in the aEGRPDA algorithm; see \cite[Algorithm 3]{soe2026golden}.
\end{remark}
\vspace{8pt}
\begin{remark}
Here, we present an example that satisfies the parameter choices outlined in~\eqref{eq:select_rho_from_the_range} and \eqref{eq:select_sigma_from_the_bound}. We begin with the value of $\psi = 2$. Next, we select $\eta = \frac{1}{4}$, which is admissible according to \eqref{eq:select_eta_from_the_range}. We then choose $\rho = \frac{5}{4}$ and $\sigma = \frac{11}{40}$, both of these values are valid for the chosen $\psi$ and $\rho$. 
\end{remark}
\subsection{Convergence analysis} 
This section is devoted to proving the convergence of Algorithm \ref{algorithm 1}.
\vspace{.1cm}
\begin{lemma}\label{Lemma4.1.1}
    Let $(\bar x , \bar w, \bar y)\in\mathbf{\Pi}$. Under Assumptions~\ref{assumption4} and \ref{assumption1}, let the sequence $\{(z_n,x_n,w_n,y_n,\tau_n)\}$ be generated by Algorithm \ref{algorithm 1}. Then, for any $y\in\mathbb{H}_2$ and $n\ge1$,
   \begin{multline}\label{lem:lemma_1}
        2\tau_n\mathbb{J}(x_n,w_n, y) + \frac{\psi}{\psi-1}\| \bar x-z_{n+2} \|^2 
        + \frac{1}{\beta}\| y-y_{n} \|^2 +\frac{\sigma}{2}\|x_n-x_{n+1}\|^2
        + \zeta\| x_{n+1}-z_{n+1} \|^2 \\
        \le \frac{\psi}{\psi-1}\| \bar x-z_{n+1} \|^2 
        + \frac{1}{\beta}\| \bar y-y_{n-1} \|^2
       +\frac{\sigma}{2}\|x_n-x_{n-1}\|^2 + \zeta\| x_n-z_n \|^2 \\
       - \Delta( \theta_n)\| x_n-z_{n} \|^2-\left(\frac{1}{\beta}-\frac{\sigma}{4\beta}\right)\| y_n-y_{n-1} \|^2,
    \end{multline}
where $\Delta(\theta_n)$ is defined in \eqref{eq:Delta_theta_n}.
\end{lemma}
\begin{proof}
Applying Lemma \ref{usefullemma3} to (\ref{eq:prox_primal_update}), (\ref{eq:w_n update}), and \eqref{eq:y_n update}, we have
\begin{align}\label{3.2.1}
\tau_{n}\big(f(x_{n+1})-f(\bar x)\big)
&\le \left\langle x_{n+1}-z_{n+1}+\tau_n K^*y_n+\tau_n\nabla h(x_n),\bar x-x_{n+1}\right\rangle,\nonumber\\
\tau_{n-1}\big(f(x_n)-f(x_{n+1})\big)
&\le \left\langle x_n-z_n+\tau_{n-1}K^*y_{n-1}+\tau_{n-1}\nabla h(x_{n-1}),x_{n+1}-x_n\right\rangle,\nonumber\\
g(w_n)-g(\bar w) &\le \langle y_n, w_n-\bar w\rangle.
\end{align}
Multiplying the third inequality in \eqref{3.2.1} by $\tau_n$, second by
$\theta_n=\frac{\tau_n}{\tau_{n-1}}$, and then adding the result to the first inequality in \eqref{3.2.1}, we obtain
\begin{multline}\label{eq:tau_n_1}
\tau_n\left(f(x_n)-f(\bar x)+g(w_n)-g(\bar w)\right)
\le \langle x_{n+1}-z_{n+1}, \bar x-x_{n+1}\rangle\\
+ \theta_n\langle x_n-z_n,x_{n+1}-x_n\rangle
+ \tau_n\langle K^*y_{n-1}, x_{n+1}-x_n\rangle
+ \tau_n\langle K^*y_n,\bar x-x_{n+1}\rangle\\
+ \tau_n\langle y_n,w_n-\bar w\rangle
+ \tau_n\langle \nabla h(x_{n-1}),x_{n+1}-x_n\rangle
+ \tau_n\langle \nabla h(x_n),\bar x-x_{n+1}\rangle.
\end{multline}
By adding $\tau_n\langle y,Kx_n-w_n\rangle$ to both sides of \eqref{eq:tau_n_1} followed by noting
\begin{align}\label{eq:Ky_product_collect}
&\langle K^*y_{n-1},x_{n+1}-x_n\rangle
  + \langle K^*y_n,\bar x-x_{n+1}\rangle
  + \langle y_n,w_n-\bar w\rangle \nonumber\\
&= \langle y_{n-1}-y_n,Kx_{n+1}-Kx_n\rangle
   + \langle y_n,-Kx_n+w_n\rangle,
\end{align}
and 
\begin{align}\label{eq:grad_terms_collect}
&\langle \nabla h(x_{n-1}),x_{n+1}-x_n\rangle
  + \langle \nabla h(x_n),\bar x-x_{n+1}\rangle \nonumber\\
&= \langle \nabla h(x_n)-\nabla h(x_{n-1}),x_n-x_{n+1}\rangle
   + \langle \nabla h(x_n),\bar x-x_n\rangle,
\end{align}
we obtain
\begin{multline}\label{3.2.5}
\tau_n\left(f(x_n)-f(\bar x)+\langle y, Kx_n-w_n\rangle+g(w_n)-g(\bar w)\right)
\le \langle x_{n+1}-z_{n+1}, \bar x-x_{n+1}\rangle\\
+ \theta_n\langle x_n-z_n,x_{n+1}-x_n\rangle+ \frac{1}{\beta}\langle y-y_n,  y_n-y_{n-1}\rangle
+\tau_n\langle y_{n-1}-y_n,Kx_{n+1}-Kx_n\rangle\\
+ \tau_n\langle \nabla h(x_n)-\nabla h(x_{n-1}),x_n-x_{n+1}\rangle
+ \tau_n\langle \nabla h(x_n),\bar x-x_n\rangle,
\end{multline}
where in \eqref{eq:Ky_product_collect}, we use $K\bar x= \bar w$ and for the third term on the right side of \eqref{3.2.5}, we leveraged the fact that $Kx_n-w_n=\frac{1}{\beta\tau_n}(y_n-y_{n-1})$. From \eqref{eq:conv_comb_update}, note that $x_{n+1}-x_n=(x_{n+1}-z_{n+1})-\frac{1}{\psi}(x_n-z_n)$. Substituting this fact into \eqref{3.2.5} yields
\begin{multline*}
\tau_n\left(f(x_n)-f(\bar x)+\langle y, Kx_n-w_n\rangle+g(w_n)-g(\bar w)\right)
\le \langle x_{n+1}-z_{n+1},\bar x-x_{n+1}\rangle\\
+ \theta_n\langle x_n-z_{n},x_{n+1}-z_{n+1}\rangle-\frac{\theta_n}{\psi}\| x_n-z_{n}\|^2
+  \frac{1}{\beta}\langle y-y_n,  y_n-y_{n-1}\rangle\\
+ \tau_n\langle y_{n-1}-y_n,Kx_{n+1}-Kx_n\rangle
+ \tau_n\langle \nabla h(x_n)-\nabla h(x_{n-1}),x_n-x_{n+1}\rangle\\
+ \tau_n\langle \nabla h(x_n),\bar x-x_n\rangle.
\end{multline*}
By using the convexity of $h$, that is $\tau_n\langle \nabla h(x_n),\bar x-x_n\rangle\le \tau_n\left(h(\bar x)-h(x_n)\right)$, together with the definition of $\mathbb{J}$ in~\eqref{eq:primal_dual_gap} yields
\begin{multline}\label{lemma4.1_.1}
\tau_n\mathbb{J}(x_n,w_n,y)
\le \langle x_{n+1}-z_{n+1},\bar x-x_{n+1}\rangle
+ \theta_n\langle x_n-z_{n},x_{n+1}-z_{n+1}\rangle\\
-\frac{\theta_n}{\psi}\| x_n-z_{n}\|^2
+ \frac{1}{\beta}\langle y-y_n,  y_n-y_{n-1}\rangle
+ \tau_n\langle y_{n-1}-y_n, Kx_{n+1}-Kx_n\rangle\\
+ \tau_n\langle \nabla h(x_n)-\nabla h(x_{n-1}),x_n-x_{n+1}\rangle .
\end{multline}
Furthermore, apply Lemma \ref{UsefulLemma1}~\eqref{14a} to the first and third candidate on the right-hand side of~\eqref{lemma4.1_.1} to obtain
 \begin{multline}\label{lemma4.1_2}
     2\tau_n\mathbb{J}(x_n,w_n, y)+ \| \bar x-x_{n+1} \|^2 + \frac{1}{\beta}\| y-y_{n} \|^2\le \| \bar x-z_{n+1} \|^2+ \frac{1}{\beta}\| y-y_{n-1} \|^2 \\ 
     -\| x_{n+1}-z_{n+1} \|^2
   +2\theta_n\langle x_n-z_{n},x_{n+1}-z_{n+1}\rangle-\frac{2\theta_n}{\psi}\| x_n-z_{n}\|^2\\
   -\frac{1}{\beta}\| y_n-y_{n-1} \|^2 
   + 2\tau_n\langle y_{n-1}-y_n, Kx_{n+1}-Kx_n\rangle\\
   +2\tau_n\langle \nabla h(x_n)-\nabla h(x_{n-1}), x_n-x_{n+1}\rangle.
 \end{multline}
Now, using~\eqref{eq:step_size_update}, Remark \ref{rmk:2} and the Cauchy--Schwarz inequality, we have
 \begin{equation}\label{lemma4.1_3}
     \begin{aligned}
        2\tau_n\langle \nabla h(x_n)-\nabla h(x_{n-1}), x_n-x_{n+1}\rangle&\le
         2\tau_n\| \nabla h(x_n)-\nabla h(x_{n-1}) \| \| x_n-x_{n+1} \| \\ & 
         \le{\sigma}\|  x_n - x_{n-1} \| \| x_n-x_{n+1} \|\\ &
          \le\frac{\sigma}{2}\|  x_n - x_{n-1} \|^2 + \frac{\sigma}{2}\| x_n-x_{n+1} \|^2.
     \end{aligned}
 \end{equation}
Similarly, from (\ref{eq:step_size_update}) and Remark \ref{rmk:2}, we get 

\begin{equation}\label{lemma4.1_4}
    \begin{aligned}
       2\tau_n\langle y_{n-1}-y_n, Kx_{n+1}-Kx_n\rangle&\le 2\tau_n \| Kx_n-Kx_{n+1} \|\| y_n-y_{n-1} \| \\ & 
        \le\frac{\sigma}{\sqrt{\beta}}\| x_n-x_{n+1} \|\| y_n-y_{n-1} \|\\&
        \le\sigma\| x_n-x_{n+1} \|^2 +\frac{\sigma}{4\beta}\| y_n-y_{n-1} \|^2.
    \end{aligned}
\end{equation}
From \eqref{eq:conv_comb_update}, see that
\begin{equation}\label{derived_equality2}
    \| \bar x-x_{n+1} \|^2= \frac{\psi}{\psi-1}\| \bar x-z_{n+2} \|^2 - \frac{1}{\psi-1}\| \bar x-z_{n+1} \|^2+ \frac{1}{\psi}\| x_{n+1}-z_{n+1} \|^2.
    \end{equation}
Combine \eqref{lemma4.1_2}, \eqref{lemma4.1_3}, \eqref{lemma4.1_4} and \eqref{derived_equality2}, and then add $\frac{\sigma}{2}\|x_n-x_{n+1}\|^2$ to the both sides of the result to obtain
\begin{multline*}
        2\tau_n\mathbb{J}(x_n,w_n, y) + \frac{\psi}{\psi-1}\| \bar x-z_{n+2} \|^2 + \frac{1}{\beta}\| y-y_n \|^2+\frac{\sigma}{2}\|x_n-x_{n-1}\|^2
        \\\le \frac{\psi}{\psi-1}\| \bar x-z_{n+1} \|^2+ \frac{1}{\beta}\| y-y_{n-1} \|^2 +\frac{\sigma}{2}\|x_n-x_{n+1}\|^2\\
        -\left(1+\frac{1}{\psi}\right)\| x_{n+1}-z_{n+1} \|^2
        +2\sigma\|x_n-x_{n+1}\|^2 
         +2\theta_n\langle x_n-z_{n},x_{n+1}-z_{n+1}\rangle\\
         -\frac{2\theta_n}{\psi}\| x_n-z_{n}\|^2
         - \left(\frac{1}{\beta}- \frac{\sigma}{4\beta}\right)\| y_n-y_{n-1} \|^2.
\end{multline*}
Again substituting $x_{n+1}-x_n=(x_{n+1}-z_{n+1})-\frac{1}{\psi}(x_n-z_n)$ yields
     \begin{multline}\label{lemma4.1_5}
        2\tau_n\mathbb{J}(x_n,w_n, y) + \frac{\psi}{\psi-1}\| \bar x-z_{n+2} \|^2 + \frac{1}{\beta}\| y-y_n \|^2+\frac{\sigma}{2}\|x_n-x_{n-1}\|^2
        \\\le \frac{\psi}{\psi-1}\| \bar x-z_{n+1} \|^2 + \frac{1}{\beta}\| y-y_{n-1} \|^2 +\frac{\sigma}{2}\|x_n-x_{n+1}\|^2\\
        -\left(1+\frac{1}{\psi}-2\sigma\right)\| x_{n+1}-z_{n+1} \|^2
         +2\left(\theta_n-\frac{2\sigma}{\psi}\right)\langle x_n-z_{n},x_{n+1}-z_{n+1}\rangle\\
         -\left(\frac{2\theta_n}{\psi}-\frac{2\sigma}{\psi^2}\right)\| x_n-z_{n}\|^2
         - \left(\frac{1}{\beta}- \frac{\sigma}{4\beta}\right)\| y_n-y_{n-1} \|^2.
    \end{multline}
By \eqref{eq:select_sigma_from_the_bound}, we have $\sigma<\frac{\chi}{2}$. Therefore, applying Young's inequality with weight $\tau:=\chi-2\sigma>0$ yields
\begin{align}
2\left(\theta_n-\frac{2\sigma}{\psi}\right)
\langle x_n-z_{n},x_{n+1}-z_{n+1}\rangle
&\le\tau\|x_{n+1}-z_n\|^2+\frac{(\theta_n-2\sigma/\psi)^2}{\tau}
\|x_n-z_n\|^2.
\label{eq:local_weighted_young}
\end{align}
Substituting \eqref{eq:local_weighted_young} back into
\eqref{lemma4.1_5} yields $\tau-1-\frac1\psi+2\sigma=-\zeta$ as the coefficient of $\|x_{n+1}-z_{n+1}\|^2$. Further, the coefficient associated with $\|x_n-z_{n}\|^2$ is
\[
Q(\theta_n):=
\frac{(\theta_n-2\sigma/\psi)^2}{\chi-2\sigma}
-\frac{2\theta_n}{\psi}+\frac{2\sigma}{\psi^2}.
\]
Note that with some basic calculations, this term can be rewritten as
\begin{align*}
Q(\theta_n)
=\frac{(\theta_n-2\sigma/\psi)^2
-(2\theta_n/\psi-2\sigma/\psi^2)(\chi-2\sigma)}
{\chi-2\sigma}
&=\frac{\theta_n^2-\frac{2\beta}{\psi}\theta_n
+\frac{2\sigma\chi}{\psi^2}}{\chi-2\sigma}\\
&=\zeta-\Delta(\theta_n).
\end{align*}
where
\begin{equation}\label{eq:Delta_theta_n}
\Delta(\theta_n):=\frac{\chi\zeta+\frac{2\chi}{\psi}\theta_n-\theta_n^2
-2\sigma\left(\zeta+\frac{\chi}{\psi^2}\right)}
{\chi-2\sigma}.
\end{equation}
Further, since $1<\psi<3$ and $\zeta>0$, we have
\[
\sigma<\frac{\chi}{2}=\frac{1+\frac{1}{\psi}-\zeta}{2}<1.
\]
Thus $\frac{1}{\beta}(1-\frac{\sigma}{4})>0$. Combining these results with \eqref{lemma4.1_5} completes the proof of Lemma~\ref{Lemma4.1.1}.
\end{proof}
\begin{lemma}
\label{lem:local_step_size_bdd_below}
Suppose that $h:\mathbb{H}\to\mathbb R$ is locally smooth. If the sequences $(x_n)$ generated by Algorithm~\ref{algorithm 1} is bounded, then $(\tau_n)$ is bounded away from zero.
\end{lemma}
\begin{proof}
Since $(x_n)$ is bounded, the set
$\tilde Q=\operatorname{cl}{\{x_n:n\ge0\}}$ is compact. Thus, by the definition of local Lipschitz continuity of $\nabla h$, there exists a constant $L>0$ such that
$\|\nabla h(x_n)-\nabla h(x_{n-1})\|\le L\|x_n-x_{n-1}\|$ for all $n\ge1$. From \eqref{eq:step_size_update}, we now have
\[
\tau_n\ge\min\left\{\rho\tau_{n-1},\,\frac{\sigma}{2(L+\sqrt \beta\|K\|)}\right\}
\ge\min\left\{\tau_{n-1},\,\frac{\sigma}{2(L+\sqrt \beta\|K\|)}\right\}.
\]
By induction, we obtain $\tau_n\ge\bar \tau
:=\min\left\{\tau_0,\,\frac{\sigma}{2(L+\sqrt \beta\|K\|)}\right\}>0.$
\end{proof}

\begin{theorem}\label{thm_3.1.1}
Let $(\bar x, \bar w, \bar y)\in\mathbf{\Pi}$. Under Assumptions \ref{assumption4} and \ref{assumption1}, let $\{(z_n,x_n,w_n,y_n,\tau_n)\}$ be the sequence generated by Algorithm \ref{algorithm 1}. Then $\{(x_n,y_n)\}$ and $\{(z_n,y_n)\}$ converge to the same solution of \eqref{eq:saddle_point}.
\end{theorem}
\begin{proof}
   Since $(\bar x, \bar w, \bar y)$ is a saddle point,  from \eqref{eq:primal_dual_gap}, we have $2\tau_n\mathbb{J}(x_n,w_n,\bar y)\ge0$ $\forall n$. By Appendix~\ref{app:1}, we know that, for any $0<\theta\le\rho$, $\Delta (\theta)\ge\delta>0$. Therefore, by Lemma~\ref{Lemma4.1.1}, we obtain
   \[
   E_{n+1}(y) \le E_n(y) -d_n
   \]
\begin{equation}\label{Thm: Theorem_1}
    \begin{aligned}
     E_{n}(y) & \coloneqq \frac{\psi}{\psi-1}\| \bar x-z_{n+1} \|^2 + \frac{1}{\beta}\| \bar y-y_{n-1} \|^2+\frac{\sigma}{2}\|x_n-x_{n-1}\|^2 + \zeta\| x_n-z_n \|^2 ,\\ 
    d_n & \coloneqq \delta\| x_n-z_{n} \|^2+\left(\frac{1}{\beta}-\frac{\sigma}{4\beta}\right)\| y_n-y_{n-1} \|^2.
    \end{aligned}
\end{equation}
It follows from Lemma \ref{usefullemma2} that $\lim_{n\to\infty} E_n(y)$ exists and $\lim_{n\to\infty} d_n =0$. Consequently, $\lim_{n\to\infty}\| x_n-z_n \|=\lim_{n\to\infty}\|y_n-y_{n-1}\|=0$. Noting $x_n-z_n=\psi(x_n-z_{n+1})$, we get $\lim_{n\to\infty}\| x_n-z_{n+1} \|=0$. Therefore, by the triangle inequality, we have $\lim_{n\to\infty}\| x_n-x_{n-1} \| =0.$ Since $\lim_{n\to\infty}E_n(y)$ is finite, all the sequences $\{x_n\}$, $\{y_n\}$ and $\{z_n\}$ are bounded. Let $\{(x_{n_{k}}, y_{n_{k}})\}$ be a subsequence of $\{(x_n, y_n)\}$ such that $\{(x_{n_{k}}, y_{n_{k}})\}$ converges to $(\Tilde x, \Tilde y)$, that is, $\lim_{k\to\infty}x_{n_{k+1}}=\Tilde x$ and $\lim_{k\to\infty}y_{n_{k}}=\Tilde y$. Now noting $\lim_{n\to\infty}\|x_n-z_n\|=0$, we obtain $\lim_{k\to\infty}z_{n_{k+1}}=\Tilde x$. Furthermore, from~\eqref{3.2.1}, it follows that for all $(x,y)\in\mathbb{H}_1\times\mathbb{H}_2$,
\begin{equation*}
    \begin{aligned}
        \left\langle \frac{1}{\tau_{n_k-1}}(x_{n_{k}} - z_{n_{k}}) +  K^* y_{n_{k}-1} +  \nabla h(x_{n_{k}-1}), x - x_{n_{k}} \right\rangle 
        &\ge f(x_{n_{k}}) - f(x),\\
        \left\langle \frac{1}{\beta\tau_{n_k}} (y_{n_{k}} - y_{n_{k}-1}) - K x_{n_{k}}, y - y_{n_{k}}\right\rangle
        &\ge g^*(y_{n_{k}}) - g^*(y).
    \end{aligned}
\end{equation*}
Recall that both $f,g^*$ are lower-semi continuous function, and $\tau_n\ge\overline{\tau}$ for all $n\ge1$. By taking $n=n_k$ and passing to the limit as $k\to\infty$, we obtain
 \begin{align}\label{theorem4.1_5}
     \langle K^*\Tilde y+\nabla h(\Tilde x), x-\Tilde x \rangle&\ge f(\Tilde x)-f(x),\nonumber\\
     -\langle K\Tilde x, y-\tilde y \rangle&\ge g^*(\Tilde y)-g^*(y).
 \end{align}
The inequalities in (\ref{theorem4.1_5}) imply that $(\Tilde{x},\Tilde{y})$ is a saddle point of \eqref{eq:saddle_point}. Since Lemma~\ref{Lemma4.1.1} holds for any saddle point $(\bar x, \bar w, \bar y)\in\mathbf{\Pi}$, plugging $\bar x= \Tilde{x}$ and $\bar y=\Tilde{y}$ in \eqref{Thm: Theorem_1} yields $\lim_{k\to\infty}d_{n_{k}}(\Tilde y)=0$. Again, since $\lim_{n\to\infty}d_n(\Tilde y)$ finite, $\lim_{n\to\infty}d_n(\Tilde y)=0$. Therefore, $\lim_{n\to\infty}z_n=\Tilde{x}$ and $\lim_{n\to\infty}y_n=\Tilde{y}$. By noting $\lim_{n\to\infty}\|x_n-z_n\|=0$, this completes the proof.
\end{proof}

\subsection{Sublinear convergence rate}\label{sec4}
In this subsection, we demonstrate an ergodic sublinear rate of convergence for Algorithm~\ref{algorithm 1}, for both the function-value residual and the constraint violation. To do so,  we define the ergodic sequences
\begin{equation}\label{x_ntilde and w_ntilde}
   Q_N = \sum_{n=1}^N\tau_n,~~ \Tilde{x}_N\coloneqq \frac{1}{N}\sum_{n=1}^{N} x_n,~~~ \Tilde{w}_N\coloneqq\frac{1}{N}\sum_{n=1}^{N} w_n.
\end{equation}
\begin{theorem}\label{thm_4.0.1}
    Under Assumptions \ref{assumption4} and \ref{assumption1}, let the sequence $\{(z_n,x_n,w_n,y_n,\tau_n)\}$ be generated by Algorithm \ref{algorithm 1}. Suppose that $(\bar x, \bar w,\bar y)\in\mathbf{\Pi}$ and $b\ge 2\|\bar y\|$ for some $b>0$. Then, for every $N\ge1$,
    \begin{equation*}
       \left |\Phi(\Tilde{x}_N, \Tilde{w}_N)- \Phi^*\right| \le \frac{P_1}{2\overline{\tau}N}\hspace{.17cm}and \hspace{.17cm}\| K\Tilde{x}_N- \Tilde{w}_N \|\le \frac{P_1}{\overline{\tau}bN}.
    \end{equation*}
\end{theorem}
\begin{proof}
    Fix $y\in\mathbb{H}_2$. Then by \eqref{Thm: Theorem_1}, and \eqref{lem:lemma_1}, we have
    \begin{equation*}\label{Roc1}
        \begin{aligned}
              2\tau_n\mathbb{J}(x_n,w_n,y)\le d_n(y)-E_{n+1}(y),~~\forall n\ge1.
        \end{aligned}
    \end{equation*}
Summing over $n=1,\ldots,N$, we obtain
\begin{equation*}
\begin{aligned}
2\sum_{n=1}^{N}\tau_n\mathbb{J}(x_n,w_n,y)
&\le p_{1}(y)-p_{N+1}(y)\le p_{1}(y)\\
&= \frac{\psi}{\psi-1}\| \bar x-z_{2}\|^2
  + \frac{1}{\beta}\| y-y_0\|^2
  + \frac{\sigma}{2}\| x_{1}-x_{0}\|^2 +\zeta\|x_1-z_1\|^2.
\end{aligned}
\end{equation*}
Now, using the definition of $\Tilde{x}_N,\Tilde{w}_N$ in \eqref{x_ntilde and w_ntilde} together with the joint convexity of $\mathbb{J}(x_n,w_n,y)$ in $(x,w)$, we have
 \begin{equation*}
     \mathbb{J}(\Tilde{x}_N,\Tilde{w}_N,y)=\Phi(\Tilde{x}_N, \Tilde{w}_N)+ \langle y, K\Tilde{x}_N-\Tilde{w}_N \rangle - \Phi^*\le \frac{p_{1}(y)}{2Q_N}.
 \end{equation*}
Define $P_1\coloneqq\frac{\psi}{\psi-1}\| \bar x-z_{2} \|^2+\frac{1}{\beta} (b+\| y_0 \|)^2+ \frac{\sigma}{2}\| x_1-x_0\|^2+\zeta\|x_1-z_1\|^2$. Taking supremum over $\{y:\|y\|\le b\}$ and then using Lemma~\ref{lem:local_step_size_bdd_below} gives
\[
\sup_{\|y\|\le b}\mathbb{J}(\Tilde{x}_N,\Tilde{w}_N,y) \le \frac{P_1}{2Q_N}\le\frac{P_1}{2\overline{\tau}N}.
\]
Applying Lemma \ref{lem:separate_rate_errors} with $\varepsilon:=\frac{P_1}{2\overline{\tau}N}$, we obtain our claims.
\end{proof}

\section{An application to distributed optimisation} \label{sec:distributed}
In this section, we consider a network of $m$ agents connected by an undirected communication graph collaboratively solving
\begin{equation}\label{eq:distributed_optim}
    \min_{x\in\mathbb R^d}\sum_{i=1}^m\bigl(f
    _i(x) + h_i(x)\bigr).
\end{equation}
Each agent $i\in\{1,\ldots,m\}$ has access to its own functions $f_i:\mathbb R^d\to(-\infty,+\infty]$ and
$h_i:\mathbb R^d\to\mathbb R$. In this context,
$m$ represents the number of agents, and $n$ denotes the dimension of the decision variable. Throughout this section, we adhere to the following assumption.

\medskip
\begin{assumption}\label{ass:functions}
The functions $f_i$ are proper, lower semicontinuous and convex, and their proximal operator can be evaluated efficiently. Each $h_i$ is convex and locally smooth. Problem \eqref{eq:distributed_optim} has a minimiser, and
\begin{equation}\label{eq:saddle_point_qualification}
 \bigcap_{i=1}^m\operatorname{ri}(\operatorname{dom} f_i)\neq\varnothing.
\end{equation}
\end{assumption}

\subsection{Product space notation}
Let $\mathcal G=(\mathcal V,\mathcal E)$ be an undirected connected graph with $\mathcal V=\{1,\ldots,m\}$ vertices. We write $ \mathcal N_i:=\{j\in\mathcal V:\{i,j\}\in\mathcal E\}$ for the neighbours of agent $i$.
By introducing a local copy $x^i\in\mathbb R^d$, for each agent $i=1,\ldots,m$, problem~\eqref{eq:distributed_optim} can be equivalently written as
\begin{equation}\label{eq:local_distributed}
    \min_{x^1, x^2,\ldots,x^m\in\mathbb R^d}\sum_{i=1}^m\bigl(f_i(x^i) + h_i(x^i)\bigr)~~\text{subject to}~~x^1=x^2=\cdots=x^m.
\end{equation}
Since every feasible point has the form $(x,\ldots,x)$, $x\in\mathbb R^d$, the objective of \eqref{eq:local_distributed} and~\eqref{eq:distributed_optim} are equivalent. We now turn our attention to defining the notation we need in this subsection. Following \cite{atenas2025distributed, malitsky2026first,shi2015proximal}, given $m$ coloumns vectors $x^1,x^2,\ldots x^m\in\mathbb R^d$, we denote
\begin{equation*}
   \bx= (x^1,\ldots,x^m)^\top=\begin{pmatrix}
       {(x^1)}^\top \\
       \vdots\\
       (x^m)^\top
   \end{pmatrix}\in\mathbb R^{m\times d},
\end{equation*}
and for the functions in \eqref{eq:distributed_optim}, we define
\begin{equation}\label{eq:f_and_h}
   f(\bx)=\sum_i f_i(x^i),~~h(\bx)=\sum_i h_i(x^i).
\end{equation}
Under this notation, the proximal operator of $f$ (with $\tau>0$) and the gradient of $h$ are given by
\begin{equation*}
    \prox_{\tau f}(\bx) = \begin{pmatrix}
        \prox_{\tau f_1}(x^1)^\top\\
        \vdots\\
        \prox_{\tau f_m}(x^m)^\top
    \end{pmatrix}
    ~~\text{and}~~
    \nabla h(\bx) = \begin{pmatrix}
        \nabla h_1(x^1)^\top\\
        \vdots\\
        \nabla h_m(x^m)^\top
    \end{pmatrix},
\end{equation*}
respectively.
\subsection{An adaptive distributed primal-dual algorithm}
In this section, we derive an adaptive algorithm suitable for a distributed optimisation setting in which an agent has access to its own objective function and exchanges information with its neighbours. The proposed algorithm uses local gradient information obtained during the iterations, without requiring global Lipschitz constants for the gradients. To derive its distributed implementation, it is convenient to have the following definition, which describes the communication network between agents~\cite{shi2015extra,malitsky2026first}.
\begin{definition}\label{def_mixing_matrices}
    Consider an undirected connected graph $\mathcal{G}= (\mathcal{V}, \mathcal{E})$, with $m$ vertices. Then a matrix $W=(W_{ij})\in\mathbb R^{m\times m}$ is called a mixing matrix if it satisfies the following assumptions.
    \begin{enumerate}[(i)]
    \item (Decentralised) for $i\ne j$, $W_{ij}>0$ if $\{i,j\}\in\mathcal E$, and $W_{ij}=0$ otherwise;
     \item (Symmetry) $W=W^{\mathsf T}$;
    \item (Null space) $\operatorname{Ker}(I-W)=\operatorname{Span}(\bf 1)$, where $\mathbf{1}=(1,\ldots,1)$;
    \item (Spectrum) $I\succeq W\succ -I$.
    \end{enumerate}
\end{definition}
Let $M=\sqrt\frac{I-W}{2}$. Then $\operatorname{Ker}(M)=\operatorname{Ker}(M^2)=\operatorname{Ker}(I-W)=\operatorname{Span}(\bf 1)$, where $\mathbf{1}=(1,\ldots,1)$. Consequently, $M\bx=0$ if and only if $x^1=\cdots=x^m$, in which case we say $\bx$ is a consensus point. Thus, problem~\eqref{eq:local_distributed} is equivalent to solving
\begin{equation}\label{eq:equiv_distributed}
    \min_{\bx\in\mathbb R^{m\times d}} f(\bx)+\iota_{0}(M\bx) + h(\bx).
\end{equation}
Since $\iota_{\{0\}}^*=0$, its saddle point problem is
\begin{equation}\label{eq:equiv_distributed_saddle}
    \min_{\bx\in\mathbb R^{m\times d},y\in\mathbb R^{m\times d}} \mathbb L(\bx, \by)=f(\bx) + \langle M\bx, y\rangle + h(\bx).
\end{equation}
The formulation presented in~\eqref{eq:equiv_distributed} is an instance of~\eqref{1.1} with $\mathbb H_1=\mathbb H_2=\mathbb R^{m\times d}$,
$K:=M$, and $g=\iota_{\{0\}}$. Further, by \eqref{eq:saddle_point_qualification}, since $\tilde x\in\bigcap_i\ri(\dom f_i)$, it follows that $\tilde{\bx}=\mathbf{1}\tilde x^\top\in\ri(\dom f)$ and $K\tilde{\bx}=0$. Since $\dom g=\{0\}$, the linear-image rule for relative interiors \cite[Corollary~6.15]{bauschke2017correction} yields
\begin{equation*}
  0=K\tilde{\bx}
  \in\ri\bigl(K(\dom f)\bigr)
  =\ri\bigl(K(\dom f)-\dom g\bigr).
\end{equation*}
This is precisely the assumption we have made in Assumption \ref{assumption1}. Additionally, since $h$ is finite everywhere, we have $\dom(f+h)=\dom f$. Therefore, provided that~\eqref{eq:distributed_optim} has a minimiser, a saddle point of $\mathbb L$ will always exist. We can now apply Algorithm~\ref{algorithm 1} to solve~\eqref{eq:distributed_optim}. In this case, we do not need information of the Lipschitz constant of $\nabla h$, but we do use $\|M\|$ in the algorithm, which can be computed from the mixing matrix $W $. In particular, we have the following:
\begin{equation*}
    \|K\|^2=\|M\|^2 = \frac{1}{2}\|I-W\|= \frac{1-\lambda_{\min}(W)}{2}.
\end{equation*}
Now applying Algorithm \ref{algorithm 1} to \eqref{eq:equiv_distributed} yields the following primal-dual updates:
\begin{align}\label{eq:primal_dual_cpt_form}
\begin{cases}
 \bz_n&=\frac{\psi-1}{\psi}\bx_{n-1}+\frac{1}{\psi}\bz_{n-1},\\
 \bx_n&=\prox_{\tau_{n-1}f}
       \bigl(\bz_n-\tau_{n-1}
        (\nabla h(\bx_{n-1})+M\by_{n-1})\bigr),\\
 \by_n&=\by_{n-1}+\beta\tau_nM\bx_n.
\end{cases}
 \end{align}
The above implementation is not suitable for a distributed setting, as $M$ need not satisfy Definition \ref{def_mixing_matrices}. To address this issue, we set $\by_0=0$ and define $\bp_n:=M\by_n$. Multiplying the last equation in \eqref{eq:primal_dual_cpt_form} by $M$ therefore gives 
\begin{equation*}
 \bp_n=\bp_{n-1}+\beta\tau_nM^2\bx_n
     =\bp_{n-1}+\frac{\beta\tau_n}{2}(I-W)\bx_n.
\end{equation*}
With this preparation in place, we obtain the following compact Algorithm with adaptive step-sizes for solving \eqref{eq:distributed_optim}.
\begin{algorithm}[H]
\caption{Adaptive Extended GRPDA (AE-GRPDA) for (\ref{eq:distributed_optim}).}
\label{algorithm_distributed}
\begin{algorithmic}[1]
\State \textbf{Initialization:} 
Let $\bx_0 \in \mathbb{R}^{m\times d}$, $\bz_0 = \bx_0$ and $\bp_0=0$. Choose $\rho,\sigma$ from~\eqref{eq:select_rho_from_the_range}-~\eqref{eq:select_sigma_from_the_bound}, respectively. Let $\beta >0$ and $\tau_0>0$.
    \State \textbf{Step 1:} \emph{Compute} 
        \begin{align*}
            \bz_n&=\frac{\psi-1}{\psi}\bx_{n-1}+\frac{1}{\psi}\bz_{n-1},\\
            \bx_n&=\prox_{\tau_{n-1}f}
       \bigl(\bz_n-\tau_{n-1}
        (\nabla h(\bx_{n-1})+M\by_{n-1})\bigr).
            \end{align*}
    \State \textbf{Step 2:} \emph{Update}
    \begin{equation}
         \begin{aligned}
         L_n&=\frac{\|\nabla h(\bx_n)-\nabla h(\bx_{n-1}\|}{\|\bx_n-\bx_{n-1}\|},\\
            \tau_n &= \min\left\{\rho\tau_{n-1}, ~\frac{\sigma}{2L_n+\sqrt{2\beta}\sqrt{1-\lambda_{\min}(W)}}\right\}.\label{eq:39c_distributed}
        \end{aligned}
    \end{equation}
    \State \textbf{Step 3:} \emph{Compute}    
    \begin{align*}
   \bp_n= \bp_{n-1}+\frac{\beta\tau_n}{2}(I-W)\bx_n.
    \end{align*}
    \State \textbf{Step 4:} Let $n \leftarrow n+1$ and return to \textbf{Step 1}.
\end{algorithmic}
\end{algorithm}
Here, the local approximations of the Lipschitz constants of $h_i$'s are computed as \begin{equation}\label{eq:correctsecant}
 L_n=
 \left(
 \frac{\displaystyle\sum_{i=1}^m
       \|\nabla h_i(x_n^i)-\nabla h_i(x_{n-1}^i)\|^2}
      {\displaystyle\sum_{i=1}^m
       \|x_n^i-x_{n-1}^i\|^2}
 \right)^{1/2}.
\end{equation}
For $n\ge1$, and $i\in\{1,\ldots,m\}$, the agentwise implementation is
\begin{align*}
\begin{cases}
 z_n^i&=\frac{\psi-1}{\psi}x_{n-1}^i+\frac1\psi z_{n-1}^i,\\
 x_n^i&=\prox_{\tau_{n-1}f_i}
  \bigl(z_n^i-\tau_{n-1}
       (\nabla h_i(x_{n-1}^i)+p_{n-1}^i)\bigr),\\
       \tau_n &= \min\left\{\rho\tau_{n-1}, ~\frac{\sigma}{2L_n+\sqrt{2\beta(1-\lambda_{\min}(W)})}\right\},\\
  p_n^i&=p_{n-1}^i+
       \frac{\beta\tau_n}{2}
       \sum_{j\in\mathcal N_i}W_{ij}(x_n^i-x_n^j),
\end{cases}
\end{align*}
where $L_n$ is computed as above. Next, we have the following theorem regarding the convergence of Algorithm~\ref{algorithm_distributed}.

\begin{corollary}
\label{cor:distributed_convergence}
Suppose that Assumption~\ref{ass:functions} holds and $W$ satisfies Definition~\ref{def_mixing_matrices}. Let $\{(\bx_n,\bz_n,\bp_n,\tau_n)\}$ be generated by
Algorithm~\ref{algorithm_distributed}. Then there exists a saddle point $(\bx^*,\by^*)$ of~\eqref{eq:equiv_distributed_saddle} such that the following hold:
\begin{enumerate}[(i)]
    \item Both sequences $\{\bx_n\}$ and $\{\bz_n\}$ converge to $\bx^*=\mathbf1(x^*)^\top$, where $x^*$ solves \eqref{eq:distributed_optim}.
    In particular, $x_n^i\to x^*$ and $z_n^i\to x^*$ for every $i=1,\ldots,m$.

    \item The sequence $\{\bp_n\}$ converges to
    $\bp^*=U\by^*$, where $\by^*$ solves the dual problem
    \[
        \max_{\by\in\mathbb R^{m\times d}}
        -(f+h)^*(-U\by),
    \]
    and $\bp^*$ solves its equivalent formulation
    \[
        \max_{\substack{\bp\in\mathbb R^{m\times d}\\
                         \mathbf1^\top\bp=0}}
        -\sum_{i=1}^m(f_i+h_i)^*(-p^i).
    \]
    \item For $N\ge1$, define
\[
    S_N:=\sum_{n=1}^{N}\tau_n,
    ~~~~~~
    \widetilde{\bx}_N
    :=\frac{1}{S_N}\sum_{n=1}^{N}\tau_n\bx_n.
\]
Then there exist constants $C_{\mathrm{obj}},C_{\mathrm{feas}}>0$ such that
\[
    \left|
    \sum_{i=1}^{m}
    \bigl(f_i(\widetilde x_N^i)+h_i(\widetilde x_N^i)
          -f_i(x^*)-h_i(x^*)\bigr)
    \right|
    \le \frac{C_{\mathrm{obj}}}{N}
    ~~\text{and}~~
    \|M\widetilde{\bx}_N\|
    \le \frac{C_{\mathrm{feas}}}{N}.
\]
In particular, $\|\widetilde x_N^i-\widetilde x_N^j\|=O(1/N)$
for every $i,j$.
\end{enumerate}
\end{corollary}

\begin{proof}
Since $h_i$ are locally smooth and $f_i$ are proper convex lsc, it follows from \eqref{eq:f_and_h} that $h$ is locally smooth and $f$ is also proper convex and lsc. Further since $g=\iota_{\{0\}}$, the auxiliary update gives $w_n=0$ for every $n\ge1$. Therefore the conclusion follows from Theorem~\ref{thm_3.1.1} and Theorem \ref{thm_4.0.1}.
\end{proof}

\begin{remark}
\label{rem:local_curvature}
In Algorithm~\ref{algorithm_distributed}, each agent $i$ may instead compute
\[
 \ell_{n,i}
 =
 \begin{cases}
 \displaystyle
 \frac{\|\nabla h_i(x_n^i)-\nabla h_i(x_{n-1}^i)\|}
      {\|x_n^i-x_{n-1}^i\|},
 & x_n^i\neq x_{n-1}^i,\\[6pt]
 0,& x_n^i=x_{n-1}^i,
 \end{cases}
\]
and the agents obtain the shared estimate
\[
 L_n=\max_{1\le i\le m}\ell_{n,i}
\]
This network-wide maximum still works for the step-size rule \eqref{eq:39c_distributed} because separability gives
\[
 \|\nabla h(\bx_n)-\nabla h(\bx_{n-1})\|^2
 =\sum_{i=1}^m\ell_{n,i}^{2}
       \|x_n^i-x_{n-1}^i\|^2
 \le L_n^2\|\bx_n-\bx_{n-1}\|^2.
\]
Thus all the convergence arguments remain valid. This alternative replaces the aggregation of two scalar sums
by that of one scalar maximum. It therefore reduces the
numerical data communicated for step-size selection, although the number of communication rounds remains the same.
\end{remark}

\section{Numerical experiments}\label{sec:numerical_experiments}
In this section, we evaluate the proposed adaptive step-size rule on two distributed optimisation problems arising in image reconstruction and information matrix estimation. We compare AE-GRPDA (Algorithm~\ref{algorithm_distributed}) against Algorithm~3~\cite{atenas2025distributed}, implemented with Subroutines~4 and~5. The methods are denoted as AE-GRPDA, Alg. 3 (subroutine 4), and Alg. 3 (subroutine 5), respectively. We are interested in how their step-sizes evolve, how quickly the agents approach consensus, and the quality of the algorithms' reconstructions. We also record the proximal and gradient evaluations, since an outer iteration of a linesearch method may involve several proximal steps. The goal is to show that an adaptive step-size rule can be cheaper to implement to solve distributed optimisation than linesearch-based methods.

All numerical experiments were performed using Python 3.14.6 on a 64-bit Windows 11 Pro computer equipped with an Intel Core Ultra 7 266V processor (8 cores) and 16 GB of RAM.
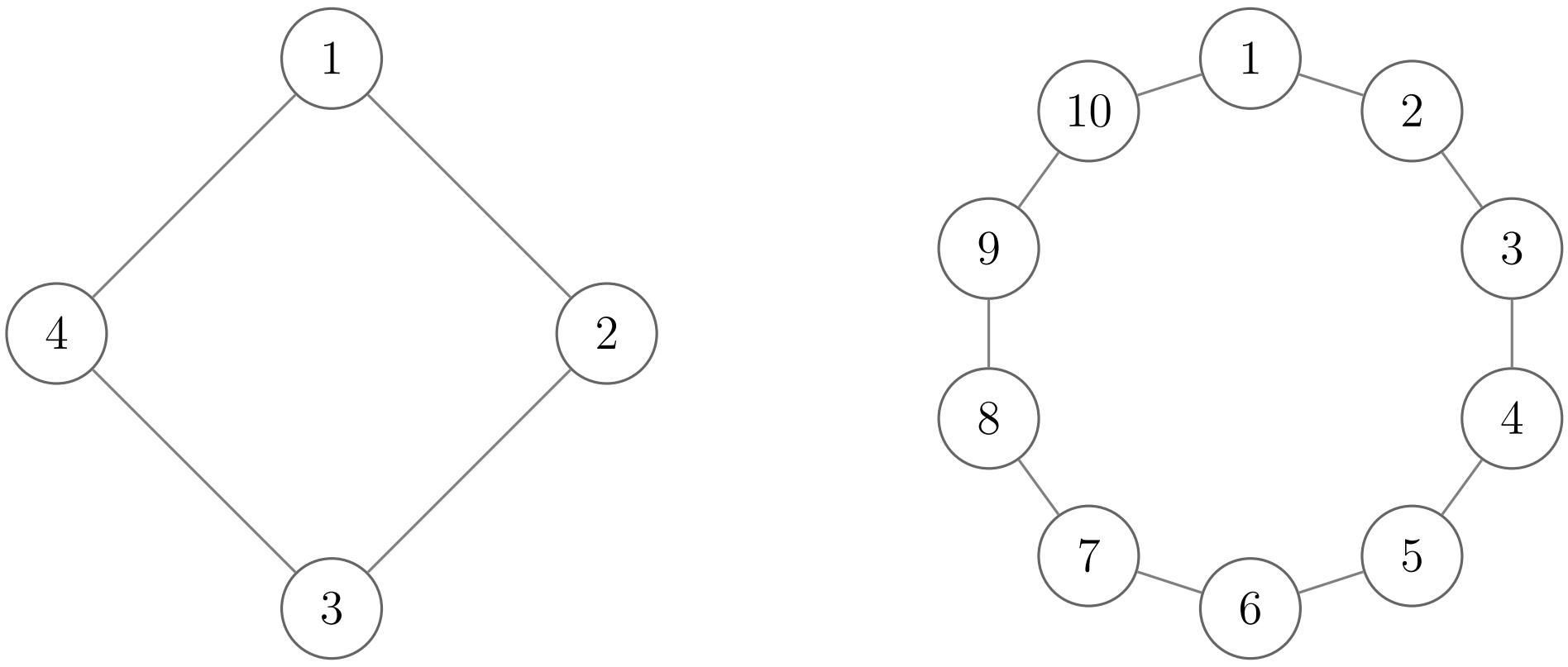
\begin{figure}[htbp!]
    \centering
    \def\ringradius{2.2cm}

    \tikzset{
        agent/.style={
            circle,
            draw=black!60,
            fill=white,
            minimum size=8mm,
            inner sep=0pt,
            line width=0.6pt
        },
        edge/.style={
            draw=black!50,
            line width=0.6pt
        }
    }

    \subfloat[Poisson image reconstruction: $m=4$.
    ]{
        \begin{minipage}[b]{0.47\linewidth}
            \centering
            \begin{tikzpicture}
                \node[agent] (a1) at (90:\ringradius)  {1};
                \node[agent] (a2) at (0:\ringradius)   {2};
                \node[agent] (a3) at (-90:\ringradius) {3};
                \node[agent] (a4) at (180:\ringradius) {4};

                \draw[edge]
                    (a1) -- (a2) -- (a3) -- (a4) -- (a1);
            \end{tikzpicture}
        \end{minipage}
    }
    \hfill
    \subfloat[Information-matrix estimation: $m=10$.
    ]{%
        \begin{minipage}[b]{0.47\linewidth}
            \centering
            \begin{tikzpicture}
                \node[agent] (b1)  at (90:\ringradius)   {1};
                \node[agent] (b2)  at (54:\ringradius)   {2};
                \node[agent] (b3)  at (18:\ringradius)   {3};
                \node[agent] (b4)  at (-18:\ringradius)  {4};
                \node[agent] (b5)  at (-54:\ringradius)  {5};
                \node[agent] (b6)  at (-90:\ringradius)  {6};
                \node[agent] (b7)  at (-126:\ringradius) {7};
                \node[agent] (b8)  at (-162:\ringradius) {8};
                \node[agent] (b9)  at (162:\ringradius)  {9};
                \node[agent] (b10) at (126:\ringradius)  {10};

                \draw[edge]
                    (b1) -- (b2) -- (b3) -- (b4) -- (b5) --
                    (b6) -- (b7) -- (b8) -- (b9) -- (b10) -- (b1);
            \end{tikzpicture}
        \end{minipage}
    }

    \caption{Undirected ring networks used in the numerical experiments.}
    \label{fig:experiment_networks}
\end{figure}
\subsection{Distributed Poisson image deconvolution}
\label{subsec:distributed_poisson}
We consider recovering an image from several blurred observations corrupted by Poisson noise. This leads to a Kullback--Leibler data fidelity
term, commonly used in Poisson imaging; see, for example,
\cite{bertero2009image,chen2023first,di2020acquire}. We follow the framework discussed in~\cite[Section~5.1]{atenas2025distributed}. Given $m$ agents and an image with $d$ pixels, our objective is to recover a non-negative image $x$ by solving
\begin{equation}\label{eq:num_poisson_problem}
    \min_{x\in\mathbb R^d_+}~\sum_{i=1}^{m}\operatorname{KL}(A_i x,y_i),
\end{equation}
\begin{figure}[htbp]
    \centering

    \subfloat[PSNR of the mean reconstruction.]{
        \begin{minipage}[b]{0.40\linewidth}
            \centering
            \includegraphics[width=\linewidth]{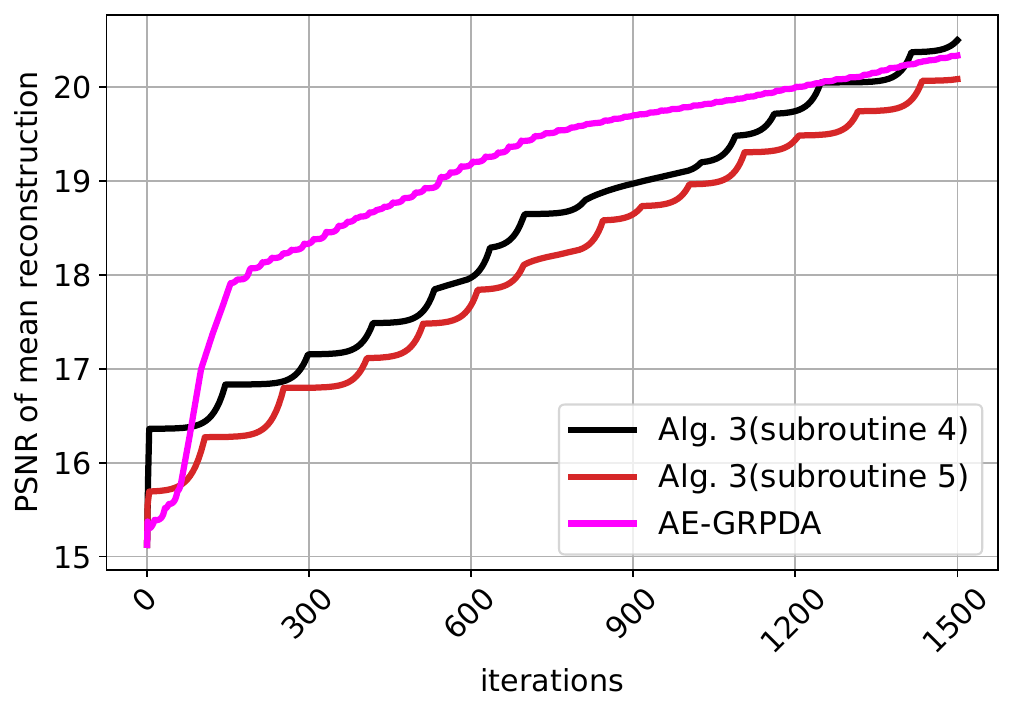}
        \end{minipage}
    }
    \hfill
    \subfloat[\# prox-grad evaluations.]{%
        \begin{minipage}[b]{0.42\linewidth}
            \centering
            \includegraphics[width=\linewidth]{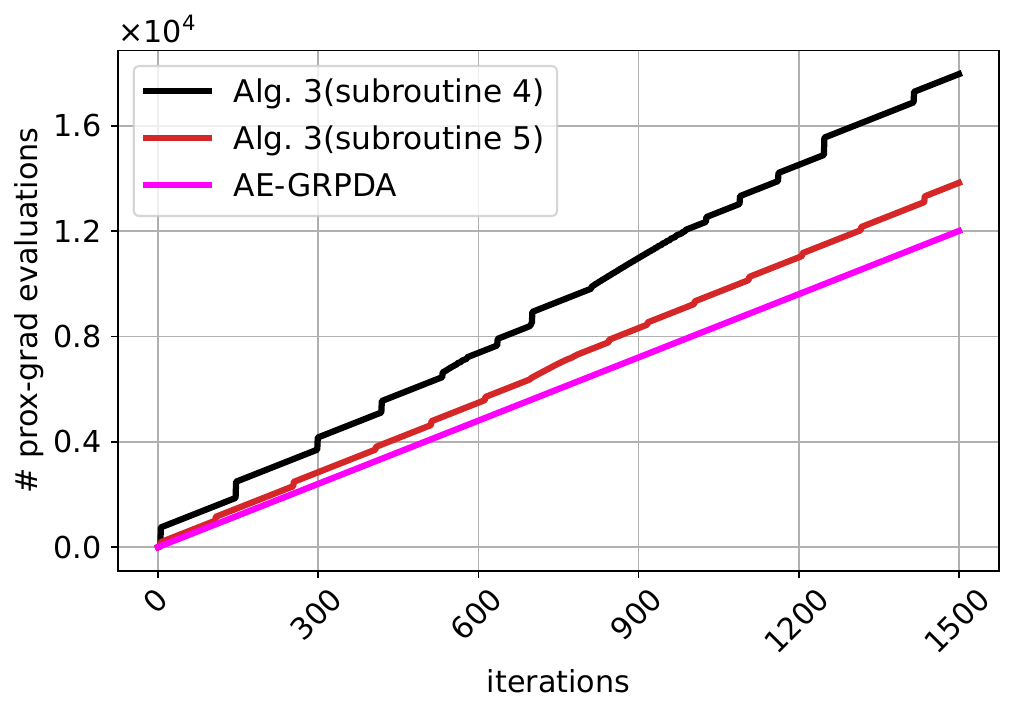}
        \end{minipage}
    }

    \caption{PSNR and normalised iterate change over
    iterations. In (a), the PSNR is calculated as
    $10\log_{10}\left(\frac{d}{\|\bar{x}_n-x_{\mathrm{true}}\|^2}\right)$ dB, where $\bar{x}_n=\frac{1}{m}\sum_{i=1}^{m}x_{n}^i$. In (b), we plot \# prox-grad evaluations for the algorithms.}
    \label{fig:poisson_psnr_iterate}
\end{figure}
\noindent
where $\operatorname{KL}(z,y)=\sum_{j=1}^{d}\left(z_j-y_j+y_j\log\frac{y_j}{z_j}\right)$, $A_i$ is the blur operator of agent $i$, and $y_i$ is its observed image. In the context of distributed
formulation, we set $f_i=\iota_{\mathbb R^d_+}$ and
$h_i(x)=\operatorname{KL}(A_i x,y_i)$, so that each agent has access to its own data. The proximal map and the gradient in this case are
\begin{equation*}
    \operatorname{prox}_{t f_i}(v)=\max\{v,0\}
    ~~\text{and}~~
    \nabla h_i(x)
    =A_i^\top\left(\mathbf 1-\frac{y_i}{A_i x}\right),
\end{equation*}
respectively. The gradients are locally Lipschitz,
where the predicted intensities corresponding to positive observations remain strictly positive.

\begin{figure}[htbp!]
    \centering

    \subfloat[Relative reconstruction error.]{
        \begin{minipage}[b]{0.4\linewidth}
            \centering
            \includegraphics[width=\linewidth]{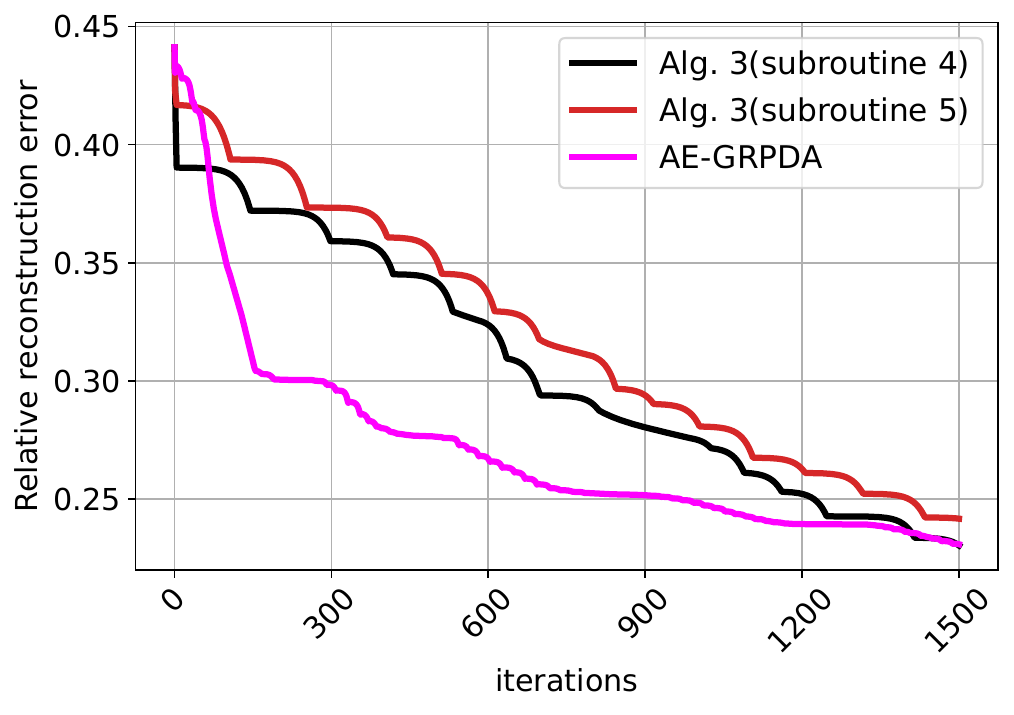}
        \end{minipage}
    }
    \hfill
    \subfloat[Feasibility residual.]{
        \begin{minipage}[b]{0.4\linewidth}
            \centering
            \includegraphics[width=\linewidth]{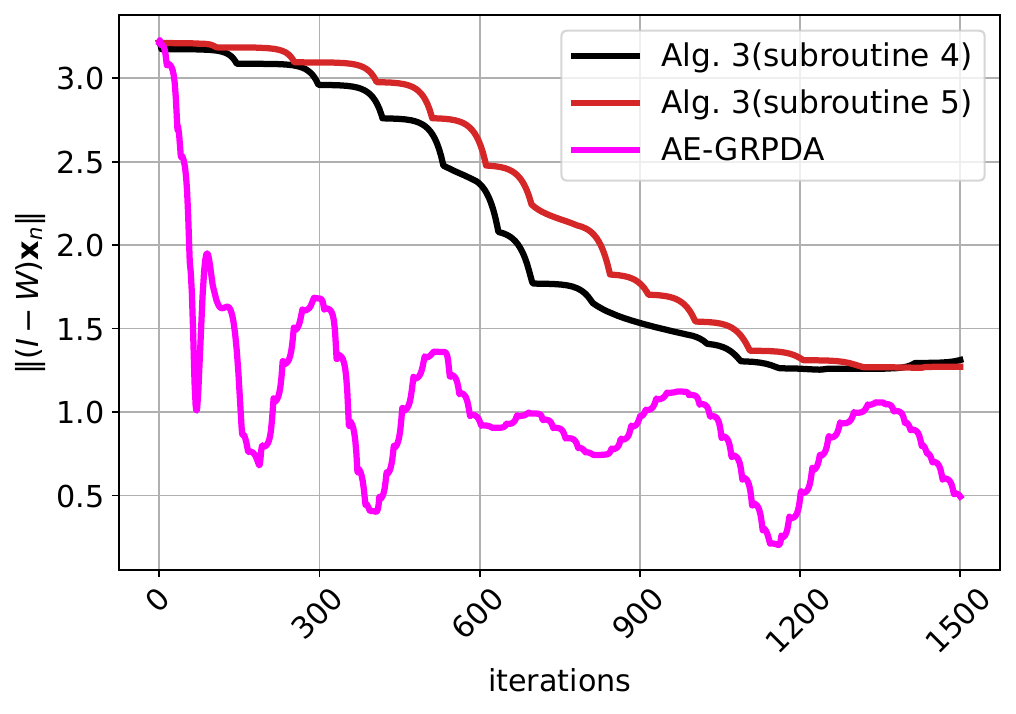}
        \end{minipage}%
    }
    \caption{Reconstruction error and consensus residual over
    iterations. In (a), we plot
    $\frac{\|\bx_n-\bx_{\mathrm{true}}\|}{\|\bx_{\mathrm{true}}\|}$.
    In (b), we plot the feasibility residual
    $\|(I-W)\bx_n\|$, where $\bx_{\mathrm{true}}$
    denotes the original image.}
    \label{fig:poisson_feasibility}
\end{figure}
\noindent
We use a $64\times64$ phantom consisting of nine ellipses as the reference image $x_{\mathrm{true}}$, with pixel intensities in $[0,1]$. The reconstruction is carried out over a network of $m=4$ agents, and for each agent $i$, the blur operator $A_i$ is defined by convolution with a normalised $15\times15$ Gaussian kernel of width $i$, with zero padding at the image boundary. Following \cite{atenas2025distributed}, we construct each kernel on a grid of $15$ equally spaced points from $-8$ to $7$ in each coordinate. We apply both the blur operators and their adjoints directly by convolution. The agents communicate over a cycle graph (see Figure \ref{fig:experiment_networks}). Let $\mathcal L$ denotes the
graph Laplacian; then we set
\begin{equation*}
    W=I-\frac{\mathcal L}{1.5\lambda_{\max}(\mathcal L)},
\end{equation*}
\begin{figure}[htbp!]
    \centering
    \includegraphics[width=\textwidth]{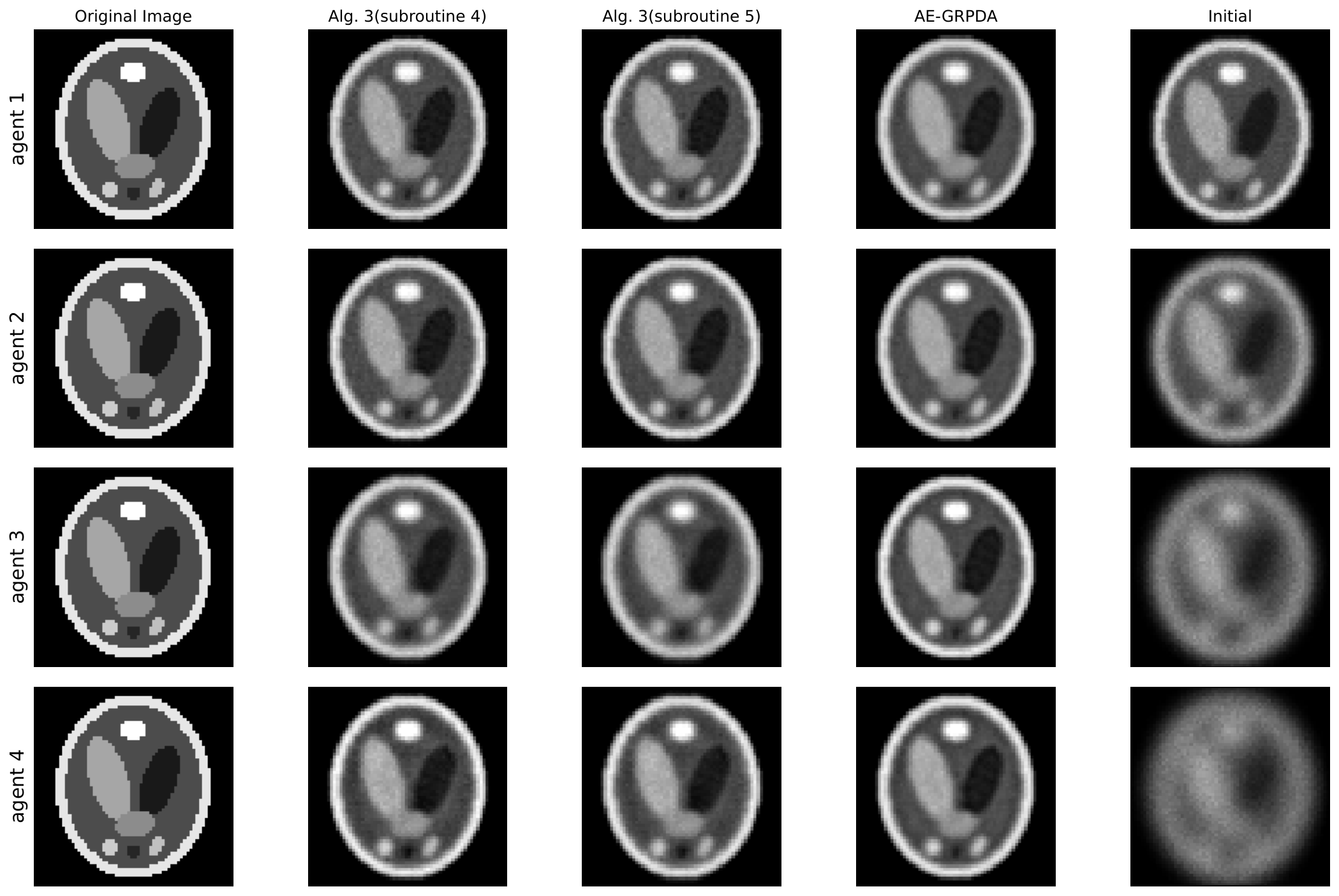}
    \caption{Reconstruction of the synthetic image from distributed blurred and noisy observations. Each row corresponds to an agent (from $1$ to $4$).
    From left to right: the original image, Alg. 3(subroutine 4), Alg. 3(subroutine 5), AE-GRPDA, and the initial noisy observation available to that agent.}
    \label{fig:poisson_reconstructions}
\end{figure}
where for the four-agent cycle, $\lambda_{\min}(W)=1/3$. Each method starts from $x^{i,0}=y_i$, and all dual variables are initialised at zero. For the two linesearch methods, following~\cite[Section~5.1]{atenas2025distributed}, we set
$\beta_{\mathrm{LS}}=2$, $\delta_L=0.5$, $\delta_K=0.499$,
the contraction factor $\rho=0.95$ and $\gamma=0.99$. For AE-GRPDA, we set $\psi=2$, $\tau_0=0.09$, $\beta=40$, $\rho=5/4$, and $\sigma=11/40$, where the last two parameters satisfy \eqref{eq:select_rho_from_the_range}--\eqref{eq:select_sigma_from_the_bound} with $\eta=1/4$. Each algorithm stops when
\begin{equation*}
    \max\left\{\|\bx_n-\bx_{n-1}\|,\,\|(I-W)\bx_n\|\right\}<10^{-2},
\end{equation*}
or after $1500$ iterations. 
\begin{figure}[htbp!]
    \centering
    \subfloat[Primal step-size.]{%
        \begin{minipage}[b]{0.40\linewidth}
            \centering
            \includegraphics[width=\linewidth]{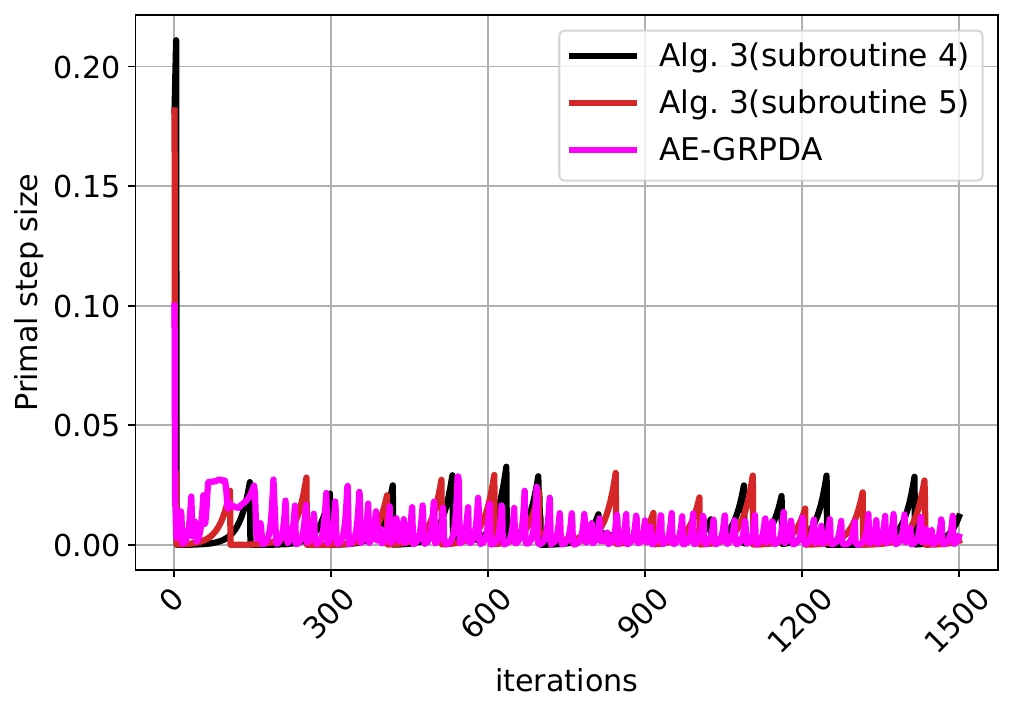}
        \end{minipage}
    }
    \hfill
    \subfloat[Normalised iterate change.
    ]{%
        \begin{minipage}[b]{0.40\linewidth}
            \centering
            \includegraphics[width=\linewidth]{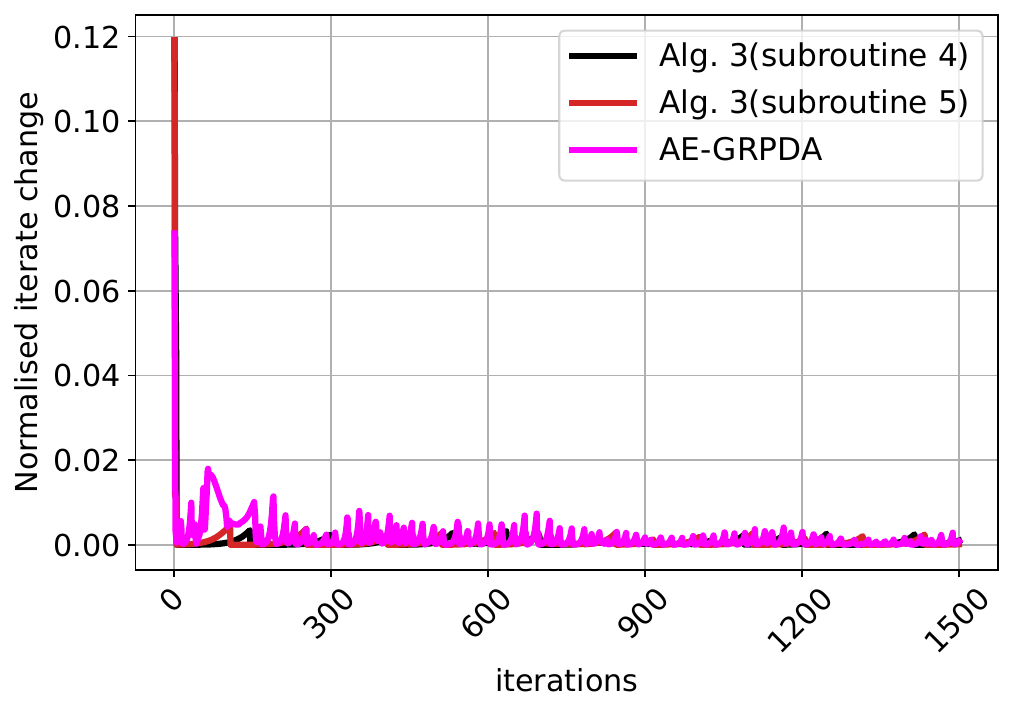}
        \end{minipage}%
    }
    \caption{Primal step-sizes and normalised iterate changes over iterations. In (a), we plot the primal step-sizes for all algorithms. In (b), we plot $\frac{\|\bx_n-\bx_{n-1}\|}{\|\bx_0-\bx_{\mathrm{true}}\|}$.}
    \label{fig:poisson_steps_iterate}
\end{figure}
We now present the numerical results obtained by running all the algorithms for this problem. Figure~\ref{fig:poisson_reconstructions} shows that all three algorithms recover the main structures of the
original image, despite the fact that blur and Poisson noise increase progressively from agents $1$ to $m$. The differences become clearer when we see the consensus residuals and reconstruction quality in Figures~\ref{fig:poisson_psnr_iterate} and \ref{fig:poisson_feasibility}. After a short initial phase, AE-GRPDA achieves smaller residuals and higher PSNR than the two linesearch variants (Subroutines 4 and 5), with a noticeable gap between the curves. Also, Figure~\ref{fig:poisson_psnr_iterate} shows
that the linesearch methods accumulate a larger combined number of proximal and gradient evaluations than AE-GRPDA. Thus, it is noticeable that AE-GRPDA achieves better reconstruction quality with fewer operator evaluations and higher PSNR than others. Finally, Figure~\ref{fig:poisson_steps_iterate}
shows that the primal step-sizes oscillate within a small range over the reported iterations, while the normalised iterate changes remain stable.

\subsection{Distributed maximum-likelihood estimation of an information matrix}\label{subsec:information_matrix_experiment}

Our second experiment concerns the covariance-estimation problem studied in~\cite[Section~5.2]{atenas2025distributed}. Given a Gaussian random variable $y\in\mathbb R^d$ with zero mean, the goal is to estimate the covariance matrix $\Sigma=\mathbb E[yy^\top]$ from observations $\{y_j\}_{j=1}^M$ distributed among $m$ agents. To achieve this goal, we form a partition of $M$ observations, where each agent $i$ has access only to the
samples $\{y_j: j\in S_i\}$. Define $s_i=|S_i|$, and $M=\sum_{i=1}^m s_i$, then the sample covariance is given by
\begin{equation*}
     Y = \frac{1}{M}\sum_{i=1}^ms_iY^i,
\end{equation*}
where $Y^i=\frac{1}{s_i}\sum_{j\in S_i}y_jy_j^\top$.

\begin{figure}[htbp!]
 \centering
 \includegraphics[width=0.94\textwidth]{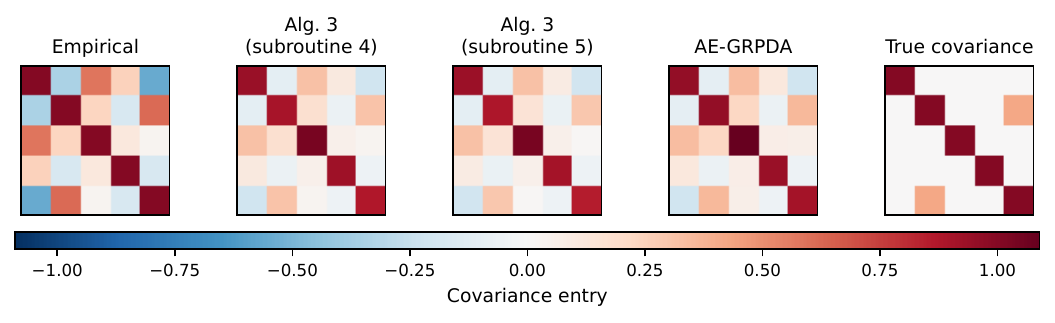}
 \caption{Covariance estimates with $\tau_0^{\mathrm LS}$ for the two linesearch subroutines and $\tau_0^{\mathrm{AE-GRPDA}}=1$ for AE-GRPDA. From left to
 right: covariance estimate by empirical data, Alg. 3(subroutine 4), Alg. 3(subroutine 5), AE-GRPDA, and the true covariance.}
 \label{fig:im_reconstructions}
\end{figure}
\noindent
In order to estimate the information matrix $P=\Sigma^{-1}$, we solve the following maximum-likelihood problem~(see \cite{vandenberghe2004convex,atenas2025distributed} for more details)
\begin{equation*}
 \min_X\sum_{i=1}^m h_i(X) +\iota_C(X),
\end{equation*}
where $h_i(X)=s_i\bigl(-\log\det X+\operatorname{tr}(XY^i)\bigr)$ and $C=\{X\in\mathbb S^d:\ell I\preceq X\preceq uI\}$ with $0<\ell<u$. Here $\mathbb S^d$ denotes the space of $d\times d$ real symmetric matrices. 
\begin{figure}[htbp!]
    \centering

    \subfloat[
        $(\tau_0^{\mathrm{LS}},1)$
    ]{%
        \begin{minipage}[t]{0.32\linewidth}
            \centering
            \includegraphics[width=\linewidth]
                {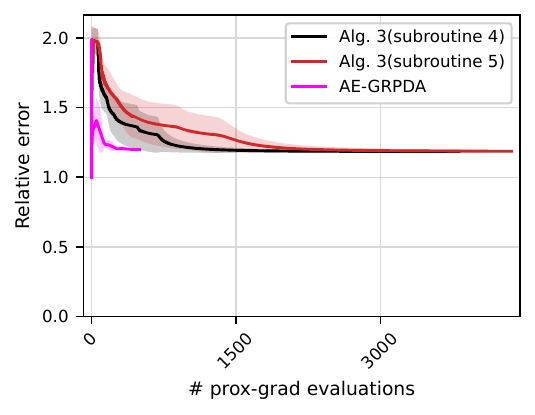}
        \end{minipage}
    }\hfill%
    \subfloat[
        $(0.1\tau_0^{\mathrm{LS}},0.1)$
    ]{%
        \begin{minipage}[t]{0.32\linewidth}
            \centering
            \includegraphics[width=\linewidth]
                {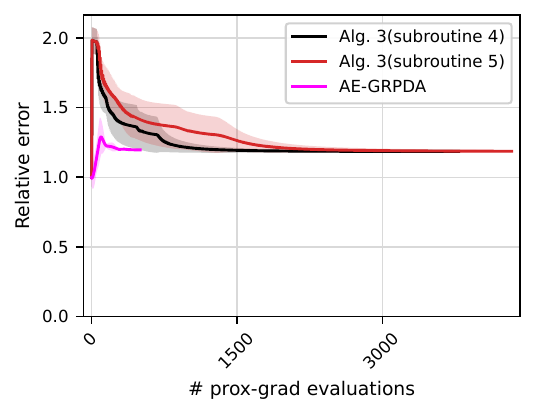}
        \end{minipage}
    }\hfill
    \subfloat[
        $(0.01\tau_0^{\mathrm{LS}},10)$
    ]{%
        \begin{minipage}[t]{0.32\linewidth}
            \centering
            \includegraphics[width=\linewidth]
                {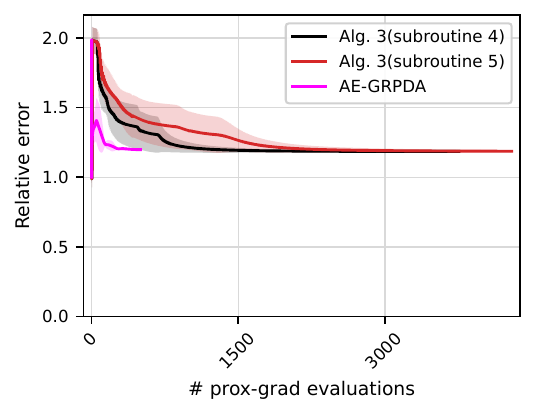}
        \end{minipage}%
    }
    \caption{Mean relative estimation error
    $r_i^l=\frac{\|\tilde X_l^i-P\|}{\|X_0^i-P\|}$
    across agents against proximal-gradient rounds,
    where $P=\Sigma^{-1}$ and $\tilde X_l^i$ is the current
    trial matrix of agent~$i$.
    Shading denotes one standard deviation across agents.
    Each step-size pair gives the initial step-sizes for the
    two linesearch methods and AE-GRPDA, respectively.}
    \label{fig:im_prox_grad}
\end{figure}
In this context, each agent has access to a local copy $X^i$ of $X$. Notice that the gradient of the smooth term $h_i$ is $\nabla h_i(X)=s_i(Y^i-X^{-1})$, and for any $\tau>0$, the proximal map of $\tau f_i$ is the projection onto $C$, computed by clipping the eigenvalues to $[\ell,u]$. For data generation, following~\cite{atenas2025distributed}, we set $m=10$, $d=5$, and one observation per agent. The agents communicate over a ring network of $10$ nodes, with the mixing matrix $W=I-\frac{\mathcal L}{1.5\lambda_{\max}(\mathcal L)}$, where
$\mathcal L$ is the graph Laplacian. We set $\ell=0.7$ and $u=1.8$, and all the algorithms are initialised with $X_0^i=I_5$ and $P_0=0$. For the linesearch methods, we take $\beta_{\mathrm{LS}}=1$, $\delta_L=0.50$, $\delta_K=0.49$,
$\gamma=0.99$, and $\rho_{\mathrm{LS}}=0.95$,
as in~\cite[Section~5.2]{atenas2025distributed}.
For AE-GRPDA, we take $\psi=2$, $\rho=\frac{5}{4}$,
$\sigma=\frac{11}{40}$, and $\beta=50$. We choose the initial step-size 
\begin{equation*}
 \tau_0^{\mathrm LS}:=\frac{\sqrt{2\delta_K}}
 {\sqrt{\beta_{\mathrm{LS}}(1-\lambda_{\min}(W))}}
\end{equation*}
for the two linesearch subroutines of \cite{atenas2025distributed}, and $\tau_0=1$ for AE-GRPDA. Each run stops if
\[
 \max\bigl\{\|\mathbf X_n-\mathbf X_{n-1}\|,\,
             \|(I-W)\mathbf X_n\|\bigr\}<10^{-3},
\]
satisfies or a $500$ iterations are reached.

We first discuss the results in Figure~\ref{fig:im_reconstructions}, which shows the inverse of the information matrix obtained from the empirical data, Alg. 3 (subroutines 4 and 5), and AE-GRPDA. The three estimates are visually similar, particularly along the diagonal, although differences from the true covariance remain in the off-diagonal entries. Following~\cite[Section~5.2]{atenas2025distributed}, we also examine progress against synchronous proximal-gradient rounds which include rejected trials (for the linesearch subroutines) and projections recomputed after step-size agreement. An agent that completes its local search retains its latest trial value while the others continue.

\begin{figure}[htbp!]
    \centering

    \subfloat[
        Feasibility residual.
    ]{
        \begin{minipage}[b]{0.40\linewidth}
            \centering
            \includegraphics[width=\linewidth]
                {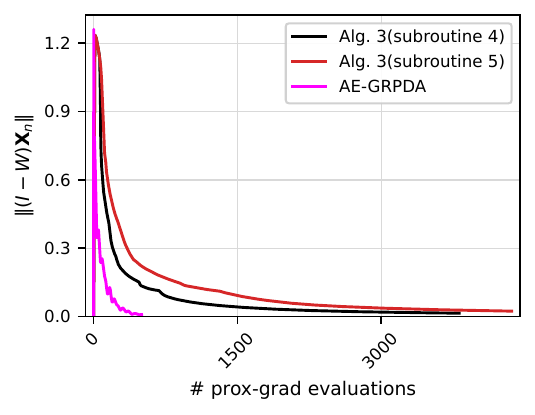}
        \end{minipage}
    }\hfill
    \subfloat[
        Relative objective gap.
    ]{%
        \begin{minipage}[b]{0.40\linewidth}
            \centering
            \includegraphics[width=\linewidth]
                {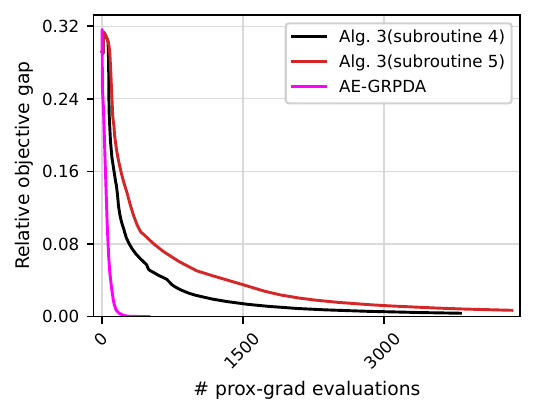}
        \end{minipage}
    }

    \caption{Consensus residual $\|(I-W)\mathbf X_n\|$ and
    relative objective gap
    $\frac{F(\bar X_n)-F(X^*)}{\max\{1,\,|F(X^*)|\}}$
    versus proximal-gradient rounds, where
    $F(\bar X_n)=\sum_{i=1}^m h_i(\bar X_n)$ and
    $\bar X_n=\frac{1}{m}\sum_{i=1}^m X_n^i$.}
    \label{fig:im_residuals}
\end{figure}
\noindent
Note that this count measures neither the total number of local evaluations across agents nor communication costs. In Figure~\ref{fig:im_prox_grad}, we report the relative estimation error for three different choices of initial step-sizes. After an initial phase, the errors decrease towards similar levels, with AE-GRPDA reaching its final level in substantially fewer rounds. Further to assess optimisation accuracy, Figure~\ref{fig:im_residuals}
reports feasibility through the consensus residual and the relative objective gap. In the latter case, the constrained minimiser $X^*$ is obtained by clipping the eigenvalues of $Y$ to $[\frac{1}{u},\frac{1}{\ell}]$ and then taking the inverse of the resulting matrix. From Figure~\ref{fig:im_residuals}, we see that AE-GRPDA satisfies the stopping criteria after $339$ proximal-gradient rounds. In contrast, the two line search methods reach the $500$-iteration limit without satisfying the tolerance, using $3814$ and $4361$ rounds, respectively. In view of residual over prox-grad evaluations, in Figure \ref{fig:im_prox_grad}, AE-GRPDA with intial steps $1$, $0.1$ and $10$ requires $339$,
$344$ and $339$ rounds, respectively, indicating little
sensitivity to these initial steps on this instance. In this experiment, AE-GRPDA achieves smaller feasibility residuals and objective gaps with fewer proximal-gradient rounds. In contrast, the two linesearch methods require more trial steps to identify step-sizes that satisfy their linesearch conditions, thereby increasing operator evaluation costs.

\section{Concluding remarks}
We established convergence of a simple adaptive primal--dual algorithm for the convex optimisation problem \eqref{1.1}, in which the smooth term does not require a global Lipschitz constant as an input to the algorithm. Furthermore, we showed that the corresponding ergodic rate of convergence does not depend on any explicit step-size cap, unlike the aEGRPDA method~\cite{soe2026golden}. We also applied the adaptive algorithm in a distributed setting to solve the multiagent minimisation problem \eqref{eq:distributed_optim} without requiring linesearch. In Algorithm \ref{algorithm_distributed}, all agents use a common primal step-size at each iteration. However, note that agreeing on this value generally requires additional rounds of communication. Therefore, a natural direction for future work is to develop an adaptive method that allows each agent to use its own step-size, thereby providing greater flexibility in practice.

\section*{Acknowledgements}
The author is grateful to his supervisors, Matthew~K.~Tam and V. Vetrivel, for their guidance, encouragement and many helpful discussions throughout his PhD.

\section*{Funding}

 The research of Santanu Soe was supported by the Prime Minister's Research Fellowship program (Project number SB23242132MAPMRF005015), Ministry of Education, Government of India, and the Melbourne Research Scholarship.

\section*{Data availability}
The Python script used to run the numerical experiments is available upon reasonable request.

\section*{Disclosure statement}

No potential conflict of interest was reported by the author.










\bibliographystyle{tfnlm}
\bibliography{interactnlmsample}

\appendix

\section{A lower bound for \texorpdfstring{$\Delta(\theta_n)$}{Delta(theta n)}}\label{app:1}
In this appendix, we establish a uniform positive lower bound for
$\Delta(\theta_n)$ whenever $0<\theta_n\le\rho$. Recall that
\[
\Delta(\theta)
=
\frac{\chi\zeta+\frac{2\chi}{\psi}\theta-\theta^2
      -2\sigma\left(\zeta+\frac{\chi}{\psi^2}\right)}
     {\chi-2\sigma}.
\]
Since the quadratic function
$\alpha(\theta):=\chi\zeta+\frac{2\chi}{\psi}\theta-\theta^2$
is concave, for every $\theta\in[0,\rho]$, we have
\[
\alpha(\theta)\ge\min\{\alpha(0),\alpha(\rho)\}
=
\min\left\{\chi\zeta,\,\chi\zeta+\frac{2\chi\rho}{\psi}-\rho^2
\right\}.
\]
By the parameter choice
in~\eqref{eq:select_sigma_from_the_bound}, it hold that $\chi-2\sigma>0$ and  
\[
2\sigma\left(\zeta+\frac{\chi}{\psi^2}\right)<\min\left\{
\chi\zeta,\,\chi\zeta+\frac{2\chi\rho}{\psi}-\rho^2
\right\}.
\]
Therefore, we obtain a positve lower bound on $\Delta(\theta_n)$, which satisfies
\[
\Delta(\theta_n)\ge
\delta:=
\frac{
\min\left\{
\chi\zeta,\,
\chi\zeta+\frac{2\chi\rho}{\psi}-\rho^2
\right\}
-2\sigma\left(\zeta+\frac{\chi}{\psi^2}\right)}
{\chi-2\sigma}>0~~\forall n\ge1.
\]
The proof of the lower bound of $\Delta$ is now concluded.
\end{document}